\documentclass{article}
\usepackage[left=1in,right=1in,top=1in,bottom=1in]{geometry}

\usepackage{amsthm,mathtools}
\usepackage{amssymb}
\usepackage{graphicx}
\usepackage{booktabs}
\usepackage{xcolor}
\usepackage{hyperref}
\AtBeginDocument{\mathchardef\mathcomma=\mathcode`\,\mathcode`\,="8000}
{\catcode`,=\active\gdef,{\mathcomma\allowbreak}}
\newcommand{\alphatype}{\hyperref[ineq:alpha]{\ensuremath{\alpha}}}
\newcommand{\nutype}{\hyperref[ineq:nu]{\ensuremath{\nu}}}
\newcommand{\epsilontype}{\hyperref[ineq:epsilon]{\ensuremath{\varepsilon}}}
\newcommand{\deltatype}{\hyperref[ineq:delta]{\ensuremath{\delta}}}

\newcommand{\alphainq}[1]{\hyperref[ineq:alpha]{\ensuremath{\alpha_{#1}}}}
\newcommand{\nuinq}[1]{\hyperref[ineq:nu]{\ensuremath{\nu_{#1}}}}
\newcommand{\epsiloninq}[1]{\hyperref[ineq:epsilon]{\ensuremath{\varepsilon_{#1}}}}
\newcommand{\deltainq}[2]{\hyperref[ineq:delta]{\ensuremath{\delta_{#1,#2}}}}

\DeclareMathOperator{\ch}{ch}

\newtheorem{theorem}{Theorem}
\newtheorem{lemma}{Lemma}
\newtheorem{definition}{Definition}

\newtheorem{proposition}{Proposition}
\newtheorem{corollary}{Corollary}
\theoremstyle{definition}
\newtheorem{example}{Example}

\begin{document}
%\let\WriteBookmarks\relax
%\def\floatpagepagefraction{1}
%\def\textpagefraction{.001}

% Running heads
%\shorttitle{Spanning-tree inequalities for the multilinear polytope}
%\shortauthors{G. Dettori and S. Di~Gregorio}

\title{Spanning-tree inequalities for the multilinear polytope}

\author{Giovanni Dettori
\thanks{ARGO team, Inria Paris, France.
             E-mail: {\tt giovanni.dettori@inria.fr}.
             }
\and
Silvia Di~Gregorio
\thanks{Université Sorbonne Paris Nord, LIPN, CNRS, UMR 7030, F-93430,
             Villetaneuse, France.
             E-mail: {\tt digregorio@lipn.fr}.
             }
}

% Corresponding author: add \cormark[1] after the author's \author line, and
% \cortext[1]{Corresponding author}

% Highlights: if the journal asks for them, they go on a separate page
% before the title page.
% \begin{highlights}
% \item
% \item
% \item
% \end{highlights}

\date{\today}

\maketitle

\begin{abstract}
The multilinear polytope is the convex hull of the binary points of the standard linearization of a binary polynomial optimization problem, which we represent by a hypergraph whose hyperedges correspond to the nonlinear monomials.
We introduce \emph{spanning-tree inequalities}, a new family of valid inequalities for this polytope.
Each of them is associated with a hyperedge $f$ and a set $F$ of other hyperedges, and is built from a spanning tree of the graph whose nodes are the hyperedges in $F$ and whose edges join the pairs of hyperedges that intersect.
We show that they are Chv\'atal--Gomory cuts of rank exactly one for the standard linearization.
They contain the odd $\beta$-cycle inequalities with a single negative hyperedge and a subclass of the running-intersection inequalities.
Neither spanning-tree nor running-intersection inequalities contain the other family, and some spanning-tree inequalities define facets that are not defined by flower, running-intersection or odd $\beta$-cycle inequalities.
Two dominance relations among spanning-tree inequalities give necessary conditions for them to define facets, and reduce the number of candidates in the separation problem.
For fixed $f$ and $F$, a most violated inequality is found by solving a minimum spanning tree problem, and, for every fixed $k$, the inequalities with $|F|\le k$ can be separated in polynomial time.
On random instances, spanning-tree inequalities with $|F|\le 3$ close on average $82.6\%$ of the integrality gap of the standard linearization, against $69.6\%$ for running-intersection
inequalities, and those with $|F|\le 2$ make Gurobi about three times faster.\end{abstract}


% ===================================================================
% MAIN TEXT
% ===================================================================

\section{Introduction}\label{sec:intro}

In binary polynomial optimization (BPO) we seek a binary point that minimizes a polynomial function.
Following~\cite{DelPiaKhajavirad2016}, we represent an instance by a hypergraph $G=(V,E)$, whose vertices correspond to the variables and whose hyperedges correspond to the monomials of the objective, together with costs $c_v$, $v\in V$, and $c_e$, $e\in E$.
The problem is then
\begin{equation}\label{pb}
\min\Bigl\{\sum_{v\in V}c_vz_v+\sum_{e\in E}c_e\prod_{v\in e}z_v\ :\ z\in\{0,1\}^V\Bigr\}.
\tag{BPO}
\end{equation}
BPO is NP-hard already when all monomials have degree two~\cite{GareyJohnson1979}, and it models a wide range of problems; we refer to~\cite{BorosHammer2002} for a survey.
A classical approach, which goes back to~\cite{Fortet1960}, introduces a variable $z_e$ for every hyperedge $e$ and linearizes the constraints $z_e=\prod_{v\in e}z_v$.
The convex hull of the resulting binary points is the \emph{multilinear polytope} $P_G$~\cite{DelPiaKhajavirad2016}, and optimizing a linear function over $P_G$ solves~\eqref{pb}.
When all hyperedges have two vertices, $P_G$ is the Boolean quadric polytope~\cite{Padberg1989}.

The polyhedral structure of $P_G$ has been studied along two lines.
The first one looks for classes of hypergraphs for which a description of $P_G$, possibly in an extended space, is known.
The standard linearization describes $P_G$ if and only if $G$ is Berge-acyclic~\cite{DelPiaKhajavirad2018,BuchheimCramaRodriguezHeck2019}.
Adding the flower inequalities gives $P_G$ if and only if $G$ is $\gamma$-acyclic~\cite{DelPiaKhajavirad2018}, adding the running-intersection inequalities gives $P_G$ when $G$ is kite-free $\beta$-acyclic~\cite{DelPiaKhajavirad2021}, and $P_G$ has a polynomial-size extended formulation when $G$ is $\beta$-acyclic~\cite{DelPiaKhajavirad2023}.
For cycle hypergraphs, the flower and the odd $\beta$-cycle inequalities describe $P_G$~\cite{DelPiaDiGregorio2021}.
More recently, the complete edge relaxation was shown to be an extended formulation of $P_G$ if and only if $G$ is $\alpha$-acyclic~\cite{DelPiaKhajavirad2026}.
Other descriptions are known when the treewidth of the hypergraph is bounded~\cite{WainwrightJordan2004,Laurent2009,BienstockMunoz2018}.
% On the algorithmic side, BPO can be solved in strongly polynomial time on $\beta$-acyclic hypergraphs~\cite{DelPiaDiGregorio2023}.
% The same holds, together with a polynomial-size extended formulation of $P_G$, when the treewidth of the incidence graph of $G$ is $O(\log(|V|+|E|))$, also in the presence of cardinality constraints~\cite{CapelliDelPiaDiGregorio2026}.
On the algorithmic side, BPO can be solved in strongly polynomial time on $\beta$-acyclic hypergraphs~\cite{DelPiaDiGregorio2023} and on hypergraphs whose incidence graph has treewidth $O(\log(|V|+|E|))$~\cite{CapelliDelPiaDiGregorio2026}.
In both cases, this remains true if we add a constraint of the form $\sum_{v\in V}z_v\in S$, for a given $S\subseteq\{0,\dots,|V|\}$, which includes cardinality and modulo constraints, and the convex hull of the binary points of $P_G$ that satisfy it has a polynomial-size extended formulation~\cite{CapelliDelPiaDiGregorio2026}.

The second line looks for valid inequalities for $P_G$ that strengthen the standard linearization on arbitrary hypergraphs, to be used as cutting planes.
The known families include the 2-link inequalities~\cite{CramaRodriguezHeck2017}, the flower inequalities~\cite{DelPiaKhajavirad2018}, the running-intersection inequalities~\cite{DelPiaKhajavirad2021} and the odd $\beta$-cycle inequalities~\cite{DelPiaDiGregorio2021}.
Running-intersection inequalities, added as cuts to the global solver BARON, reduce its running time considerably~\cite{DelPiaKhajaviradSahinidis2020}, although separating flower inequalities is already NP-hard in general~\cite{DelPiaKhajaviradSahinidis2020}.
Simple odd $\beta$-cycle inequalities, a subclass of odd $\beta$-cycle inequalities, can be separated in strongly polynomial time~\cite{DelPiaWalter2024}.
From the point of view of the Chv\'atal--Gomory procedure, almost all these inequalities have Chv\'atal rank one with respect to the standard linearization, while odd $\beta$-cycle inequalities have, in general, Chv\'atal rank two~\cite{DelPiaDiGregorio2021}.

In this paper we introduce a new family of valid inequalities for $P_G$, which we call \emph{spanning-tree inequalities}.
Each of them is associated with a hyperedge $f$ and a family $F$ of other hyperedges whose intersection graph is connected and that covers at least two vertices of $f$, and it is built from a spanning tree of this intersection graph.
Our contributions are the following.
\begin{enumerate}
\item We show that spanning-tree inequalities are Chv\'atal--Gomory cuts of rank exactly one for the standard linearization. %, and we give the largest violation of a spanning-tree inequality by a point of the standard linearization (Section~\ref{sec:spanning-tree-inequalities}).
We also show that a point of the standard linearization can violate a spanning-tree inequality by at most $1-1/c$, where $c$ is the number of vertices of $f$ that belong to some hyperedge of $F$, and that this bound is tight (Section~\ref{sec:spanning-tree-inequalities}).
\item We show that spanning-tree inequalities contain the odd $\beta$-cycle inequalities with a single negative hyperedge and a subclass of the running-intersection inequalities, that neither spanning-tree nor running-intersection inequalities contain the other family, and that some spanning-tree inequalities define facets of $P_G$ that are not defined by flower, running-intersection or odd $\beta$-cycle inequalities (Section~\ref{sec:comparison}).
\item We give two dominance relations among spanning-tree inequalities, which tell us which hyperedges are worth adding to $F$.
They yield necessary conditions for a spanning-tree inequality to be facet-defining; in particular, if $|F|\ge 2$, there must
be a $\gamma$-cycle through $f$ with hyperedges in $F\cup\{f\}$.
They also show that, in the separation problem, some sets $F$ can be ignored without missing a violated inequality (Section~\ref{sec:dominance}).
\item We show that, for fixed $f$ and $F$, the separation problem reduces to a minimum spanning tree problem, and that for every fixed bound on $|F|$ it can be solved in polynomial time (Section~\ref{sec:separation-spanning-tree}).
\item We test spanning-tree inequalities computationally (Section~\ref{sec:computationalexperiments}).
On random instances, those with $|F|\le 3$ close on average $82.6\%$ of the integrality gap of the standard linearization, against $69.6\%$ for running-intersection inequalities, and those with $|F|\le 2$, added as user cuts, make Gurobi about three times faster.
On the instances of the low autocorrelation binary sequence problem, instead, all the families that we compare give the same bound.
\end{enumerate}

The paper is organized as follows.
Section~\ref{sec:preliminaries} recalls the standard linearization, the hypergraph notions that we use and the known families of inequalities.
Sections~\ref{sec:spanning-tree-inequalities} to~\ref{sec:computationalexperiments} present the contributions listed above, in the same order, and Section~\ref{sec:conclusion} discusses some open questions.

%%%%%%%%%%%%%%%%%%%%%%%%%%%%%%%%%%%%%%%%%%%%%%%%%%%%%%%%%%%%%%%%%%%%%%
%%%%%%%%%%%%%%%%%%%%%%%%%%%%%%%%%%%%%%%%%%%%%%%%%%%%%%%%%%%%%%%%%%%%%%

\section{Preliminaries}\label{sec:preliminaries}

In this section we recall the standard linearization and the multilinear polytope, the hypergraph notions that we use, and the families of valid inequalities with which we compare spanning-tree inequalities.

\subsection{The multilinear polytope}\label{sec:bpo}

Let $G=(V,E)$ be a hypergraph, where every hyperedge has at least two vertices.

\begin{definition}[Multilinear polytope]\label{def:multilinear-polytope}
The \emph{multilinear polytope} of $G$ is
\[
P_G:=\operatorname{conv}\Bigl\{z\in\{0,1\}^{V\cup E}:\ z_e=\prod_{v\in e}z_v\ \ \forall\,e\in E\Bigr\}.
\]
\end{definition}

The \emph{standard linearization} of $G$ is the polytope defined by the inequalities
\begin{align}
z_v &\le 1 && \forall\,v\in V, \tag{\(\alpha_v\)}\label{ineq:alpha}\\
-z_e &\le 0 && \forall\,e\in E, \tag{\(\nu_e\)}\label{ineq:nu}\\
\sum_{v\in e}z_v-z_e &\le |e|-1 && \forall\,e\in E, \tag{\(\varepsilon_e\)}\label{ineq:epsilon}\\
-z_v+z_e &\le 0 && \forall\,v\in e,\ \forall\,e\in E. \tag{\(\delta_{v,e}\)}\label{ineq:delta}
\end{align}
Its binary points are exactly the binary points that define $P_G$: if $z_v=0$ for some $v\in e$, then~\eqref{ineq:delta} and~\eqref{ineq:nu} give $z_e=0$, and if $z_v=1$ for every $v\in e$, then~\eqref{ineq:epsilon} gives $z_e=1$.
Hence the standard linearization is a relaxation of $P_G$.
Moreover, $P_G$ is full-dimensional~\cite[Proposition~1]{DelPiaKhajavirad2016}.

We recall that a \emph{Chv\'atal--Gomory cut} for the standard linearization is obtained by taking a nonnegative combination of the inequalities~\eqref{ineq:alpha}--\eqref{ineq:delta} whose left-hand side has integer coefficients, and rounding down its right-hand side~\cite{ConfortiCornuejolsZambelli2014}.
Such a cut is valid for every integer point of the standard linearization, and hence for $P_G$.
A valid inequality for $P_G$ has \emph{Chv\'atal rank} zero if it is implied by the standard linearization, and rank at most one if it is implied by the standard linearization together with its Chv\'atal--Gomory cuts.

\subsection{Hypergraphs}\label{sec:graph-theory}

Two hyperedges are \emph{adjacent} if their intersection is nonempty.
Given $E'\subseteq E$, the \emph{partial hypergraph} of $G$ with hyperedge set $E'$ is $(V',E')$, where $V'$ is the union of the hyperedges in $E'$.

\begin{definition}[Intersection graph]\label{def:intersection}
Let $F\subseteq E$ be nonempty.
The \emph{intersection graph} of $F$ in $G$, denoted $I_G(F)$, is the graph with node set $F$, in which two distinct nodes $f',e'\in F$ are adjacent if and only if $f'\cap e'\neq\emptyset$.
\end{definition}

The graph $I_G(F)$ depends only on $F$, so $I_H(F)=I_G(F)$ for every partial hypergraph $H$ of $G$ whose hyperedge set contains $F$.

\begin{definition}[Berge-cycle, $\gamma$-cycle, $\beta$-cycle]\label{def:cycles}
A \emph{Berge-cycle} of length $m\ge 2$ in $G$ is a sequence $v_1,e_1,v_2,e_2,\dots,v_m,e_m,v_1$, where $v_1,\dots,v_m$ are distinct vertices, $e_1,\dots,e_m$ are distinct hyperedges, $v_i,v_{i+1}\in e_i$ for $i=1,\dots,m-1$, and $v_m,v_1\in e_m$.
A Berge-cycle is a \emph{$\gamma$-cycle} if $m\ge 3$ and, for $i=2,\dots,m$, the vertex $v_i$ belongs to $e_{i-1}$ and $e_i$ and to no other hyperedge of the cycle.
A $\gamma$-cycle is a \emph{$\beta$-cycle} if also $v_1$ belongs to $e_m$ and $e_1$ and to no other hyperedge of the cycle.
%The hypergraph $G$ is \emph{Berge-acyclic} if it contains no Berge-cycle.
\end{definition}

\subsection{Known families of valid inequalities}\label{subsec:known-inequalities}

We recall the flower inequalities~\cite{DelPiaKhajavirad2018}, the running-intersection inequalities~\cite{DelPiaKhajavirad2021} and the odd $\beta$-cycle inequalities~\cite{DelPiaDiGregorio2021}.
For flower inequalities we use the more general definition of~\cite{DelPiaDiGregorio2021}: the original one in~\cite{DelPiaKhajavirad2018} also requires that $K$ is nonempty, that the hyperedges in $K$ are pairwise disjoint, and that $|f\cap e|\ge 2$ for every $e\in K$.

\begin{definition}[Flower inequality]\label{def:flower-inequality}
Let $f\in E$, and let $K\subseteq E\setminus\{f\}$ be a family of hyperedges adjacent to $f$ such that $f\cap e\cap e'=\emptyset$ for all distinct $e,e'\in K$.
The \emph{flower inequality} with \emph{center} $f$ and \emph{neighbors} $K$ is
\[
\sum_{v\in f\setminus\bigcup_{e\in K}e}z_v+\sum_{e\in K}z_e-z_f\le\Bigl|f\setminus\bigcup_{e\in K}e\Bigr|+|K|-1.
\]
\end{definition}

\begin{definition}[Running intersection property]\label{def:running-intersection-property}
A family $\mathcal F$ of sets has the \emph{running intersection property} if there is an ordering $s_1,\dots,s_m$ of its sets such that, for every $i=2,\dots,m$, there is an index $j<i$ with $s_i\cap\bigcup_{k<i}s_k\subseteq s_j$.
Such an ordering is a \emph{running intersection ordering}, and we set $N(s_1):=\emptyset$ and $N(s_i):=s_i\cap\bigcup_{k<i}s_k$ for $i=2,\dots,m$.
\end{definition}

\begin{definition}[Running-intersection inequality~\cite{DelPiaKhajavirad2021}]\label{def:running-intersection-inequality}
Let $e_0\in E$, and let $e_1,\dots,e_m\in E$ be hyperedges adjacent to $e_0$ such that the family $\{e_0\cap e_i: i\in[m]\}$ has the running intersection property, where $[m]:=\{1,\dots,m\}$.
Fix a running intersection ordering $e_0\cap e_1,\dots,e_0\cap e_m$, and, for every $i\in[m]$ with $N(e_0\cap e_i)\neq\emptyset$, a vertex $u_i\in N(e_0\cap e_i)$.
Let $n_0:=|e_0\setminus\bigcup_{i=1}^m e_i|$.
The \emph{running-intersection inequality} with \emph{center} $e_0$ and \emph{neighbors} $e_1,\dots,e_m$ is
\begin{equation}\label{ineq:RI}
-\sum_{\substack{i\in[m]:\\N(e_0\cap e_i)\neq\emptyset}}z_{u_i}+\sum_{v\in e_0\setminus\bigcup_{i=1}^m e_i}z_v+\sum_{i=1}^m z_{e_i}-z_{e_0}\le n_0+\bigl|\{i\in[m]:N(e_0\cap e_i)=\emptyset\}\bigr|-1.
\end{equation}
\end{definition}

Running-intersection inequalities are Chv\'atal--Gomory cuts for the standard linearization~\cite{DelPiaDiGregorio2021}.
Flower inequalities are a special case of running-intersection inequalities: the sets $f\cap e$, for $e\in K$, are pairwise disjoint, so every ordering of them is a running intersection ordering in which all the sets $N(f\cap e)$ are empty, and~\eqref{ineq:RI} becomes the flower inequality.

\begin{definition}[Odd $\beta$-cycle inequality~\cite{DelPiaDiGregorio2021}]\label{def:odd-beta-cycle-inequality}
Let $C=v_1,e_1,v_2,e_2,\dots,v_m,e_m,v_1$ be a $\beta$-cycle in $G$, with $V(C):=\{v_1,\dots,v_m\}$, $E(C):=\{e_1,\dots,e_m\}$ and $e_{m+1}:=e_1$.
Let $E^-,E^+$ be a partition of $E(C)$ such that $k:=|E^-|$ is odd and $e_1\in E^-$.
Let $e_p$ be the last hyperedge of $e_1,\dots,e_m$ in $E^-$, let $D:=\{e_{p+1},\dots,e_m\}$, with $D:=\emptyset$ if $p=m$, and let $f_1,\dots,f_k$ be the hyperedges of $E^-$ in the order of $C$.
Let
\[
S_1:=\Bigl(\bigcup_{e\in E^-}e\Bigr)\setminus\Bigl(\bigcup_{e\in E^+}e\Bigr),
\qquad
S_2:=V(C)\setminus\Bigl(\bigcup_{e\in E^-}e\Bigr).
\]
Assume that the following conditions hold:
\begin{enumerate}
\item every vertex of $\bigcup_{i=1}^m e_i$ belongs to at most two of the hyperedges $e_1,\dots,e_m$;
\item for every $e_i\in E^+\setminus D$, every hyperedge of $E^-$ adjacent to $e_i$, if any, is $e_{i-1}$ or $e_{i+1}$, with indices taken cyclically;
\item no hyperedge of $D$ is adjacent to $f_i$ for an even index $i$;
\item at least one of the following holds:
\begin{enumerate}
\item every $v\in S_1$ belongs either to exactly one hyperedge of $E^-$ or to two hyperedges $f_i,f_j$ with $i$ odd and $j$ even;
\item for every $e'\in E^-$ and $e''\in D$ with $e'\cap e''\neq\emptyset$, either $e'=e_1$ and $e''=e_m$, or $e'=e_p$ and $e''=e_{p+1}$.
\end{enumerate}
\end{enumerate}
The \emph{odd $\beta$-cycle inequality} associated with $C$ and $E^-$ is
\begin{equation}\label{ineq:oddbetaineq}
\sum_{v\in S_1}z_v-\sum_{e\in E^-}z_e-\sum_{v\in S_2}z_v+\sum_{e\in E^+}z_e\le|S_1|-\bigl|\{i\in[m]:e_i\in E^-,\ e_{i+1}\in E^-\}\bigr|+\Bigl\lfloor\frac{k}{2}\Bigr\rfloor.
\end{equation}
\end{definition}

Odd $\beta$-cycle inequalities are Chv\'atal--Gomory cuts for the relaxation obtained by adding all flower inequalities to the standard linearization, and they have, in general, Chv\'atal rank two with respect to the standard linearization~\cite{DelPiaDiGregorio2021}.

%%%%%%%%%%%%%%%%%%%%%%%%%%%%%%%%%%%%%%%%%%%%%%%%%%%%%%%%%%%%%%%%%%%%%%
%%%%%%%%%%%%%%%%%%%%%%%%%%%%%%%%%%%%%%%%%%%%%%%%%%%%%%%%%%%%%%%%%%%%%%

\section{Spanning-tree inequalities}\label{sec:spanning-tree-inequalities}

In this section we introduce spanning-tree inequalities and show that they are Chv\'atal--Gomory cuts of rank exactly one for the standard linearization.
Throughout the rest of the paper, $G=(V,E)$ is a hypergraph and $P_G$ is its multilinear polytope (Definition~\ref{def:multilinear-polytope}).
We refer to \eqref{ineq:alpha}, \eqref{ineq:nu}, \eqref{ineq:epsilon} and \eqref{ineq:delta} as the inequalities of the standard linearization, and to their types as \alphatype, \nutype, \epsilontype{} and \deltatype.

The construction starts from a hyperedge $f$ and a family $F$ of other hyperedges.
At every binary point of $P_G$, if $z_e=1$ for every $e\in F$ and $z_v=1$ for every vertex $v$ of $f$ that belongs to no hyperedge of $F$, then all the vertices of $f$ have value one, and hence $z_f=1$.
Spanning-tree inequalities express this implication.
% The simplest case is $F=\{e\}$, which gives
% \[
% z_e+\sum_{v\in f\setminus e}z_v-z_f\le|f\setminus e|,
% \]
% that is, the flower inequality with center $f$ and the single neighbor $e$ (Definition~\ref{def:flower-inequality}), also called $2$-link inequality in~\cite{CramaRodriguezHeck2017}.
% When $F$ contains more hyperedges, we take a spanning tree of their intersection graph, and for each of its edges we subtract the variable of one vertex shared by its two endpoints.
% At every binary point of $P_G$, the resulting expression is equal to one if all the hyperedges of $F$ have value one, and it is at most zero otherwise.
% Hence it plays the role of $z_e$ in the case $F=\{e\}$.
If $F=\{e\}$, the implication is expressed by the flower inequality with center $f$ and the single neighbor $e$ (Definition~\ref{def:flower-inequality}), also called $2$-link inequality in~\cite{CramaRodriguezHeck2017}, where the variable $z_e$ tells us whether the only hyperedge of $F$ has value one.
If $F$ contains more hyperedges, we replace $z_e$ with an expression that plays the same role.
We take a spanning tree of the intersection graph of $F$, and from the sum of the variables of the hyperedges in $F$ we subtract, for each edge of the tree, the variable of one vertex shared by its two endpoints.
At every binary point of $P_G$, this expression is equal to one if all the hyperedges of $F$ have value one, and it is at most zero otherwise.

\begin{definition}\label{def:spanning-tree-inequality}
Let $f\in E$ and $F\subseteq E\setminus\{f\}$, and let $H$ be the partial hypergraph with hyperedge set $F\cup\{f\}$, that is,
\[
H=(V(H),F\cup\{f\}),
\qquad
V(H):=\bigcup_{e\in F\cup\{f\}}e.
\]
The sets of \emph{uncovered} and \emph{covered} vertices of $f$ with respect to $F$ are
\[
U_f:=f\setminus\bigcup_{e\in F}e,
\qquad
C_f:=f\cap\bigcup_{e\in F}e.
\]
Assume that the intersection graph $I_H(F)$ is connected and that $|C_f|\ge 2$.
Let $T=(F,E(T))$ be a spanning tree of $I_H(F)$ and, for every edge $\{f',e'\}\in E(T)$, choose a \emph{representative} vertex $v_{f'e'}\in f'\cap e'$.
The \emph{spanning-tree inequality} associated with $f$, $F$ and $T$ is
\begin{equation}\label{ineq:treeineq}
\sum_{e\in F} z_e - \sum_{\{f',e'\}\in E(T)} z_{v_{f'e'}} - z_f + \sum_{v\in U_f} z_v \le |U_f|.
\end{equation}
\end{definition}

Different choices of the representatives give, in general, different inequalities; all the results below hold for every choice, and we regard the representatives as part of $T$.
If $|C_f|=1$, then~\eqref{ineq:treeineq} is implied by the standard linearization, as we observe after the proof of Theorem~\ref{thm:tree}; this is why we require $|C_f|\ge 2$.
Under the connectivity of $I_H(F)$, this condition has a natural reading in terms of cycles: it holds if and only if $H$ contains a Berge-cycle through $f$.

\begin{lemma}\label{lem:cycle-cover}
Let $f\in E$, let $\emptyset\neq F\subseteq E\setminus\{f\}$, and let $H$ and $C_f$ be as in Definition~\ref{def:spanning-tree-inequality}.
If $H$ contains a Berge-cycle $v_1,e_1,v_2,e_2,\dots,v_m,e_m,v_1$ with $e_1=f$, then $|C_f|\ge 2$.
Conversely, if $I_H(F)$ is connected and $|C_f|\ge 2$, then $H$ contains such a Berge-cycle.
\end{lemma}

\begin{proof}
($\Rightarrow$) The hyperedges $e_2,\dots,e_m$ are hyperedges of $H$ distinct from $e_1=f$, hence they belong to $F$.
The vertices $v_1$ and $v_2$ are distinct, belong to $f$, and belong to $e_m$ and $e_2$, respectively.
Hence $v_1,v_2\in C_f$.

($\Leftarrow$) Let $a\neq b$ be two vertices of $C_f$, with $a\in e_a$ and $b\in e_b$ for some $e_a,e_b\in F$.
Let $B$ be the incidence graph of $(V(H),F)$: its nodes are the vertices in $V(H)$ and the hyperedges in $F$, and a vertex $x$ is adjacent to a hyperedge $g$ whenever $x\in g$.
Since $I_H(F)$ is connected, it contains a path from $e_a$ to $e_b$; choosing a vertex in the intersection of any two consecutive hyperedges of this path gives a walk from $a$ to $b$ in $B$.
Let $a=x_0,g_1,x_1,g_2,\dots,g_k,x_k=b$ be a shortest path from $a$ to $b$ in $B$.
Its vertices $x_0,\dots,x_k$ are distinct, its hyperedges $g_1,\dots,g_k\in F$ are distinct, and $k\ge 1$ because $a\neq b$.
% Since $f\notin F$, the sequence
% \[
% a,\ f,\ b,\ g_k,\ x_{k-1},\ g_{k-1},\ \dots,\ x_1,\ g_1,\ a
% \]
% is a Berge-cycle of length $k+1\ge 2$ with first hyperedge $f$.
Since $f\notin F$, the sequence $a,f,b,g_k,x_{k-1},g_{k-1},\dots,x_1,g_1,a$ is a Berge-cycle of length $k+1\ge 2$ with first hyperedge $f$.
\end{proof}

We observe that the validity of~\eqref{ineq:treeineq} for $P_G$ can be checked directly, and that this explains the role of the tree.
Since $P_G$ is the convex hull of its binary points, it suffices to consider a binary point $z\in P_G$.
Let $S:=\{e\in F: z_e=1\}$.
If $e\in S$, then every vertex of $e$ has value one, and so does every representative that belongs to $e$.
If $S=F$, then all the representatives have value one, and $\sum_{e\in F}z_e-\sum_{\{f',e'\}\in E(T)}z_{v_{f'e'}}=|F|-(|F|-1)=1$.
Otherwise, root $T$ at a hyperedge not in $S$: the edges joining the hyperedges of $S$ to their parents are distinct and their representatives have value one, hence $\sum_{e\in F}z_e-\sum_{\{f',e'\}\in E(T)}z_{v_{f'e'}}\le |S|-|S|=0$.
In the second case~\eqref{ineq:treeineq} holds because $z_f\ge 0$ and $z_v\le 1$ for $v\in U_f$.
In the first case every vertex of $C_f$ has value one, so $z_f=1$ if and only if $z_v=1$ for every $v\in U_f$, and~\eqref{ineq:treeineq} holds in both subcases.

\begin{figure}[htbp]
    \centering
    \includegraphics[width=0.55\textwidth]{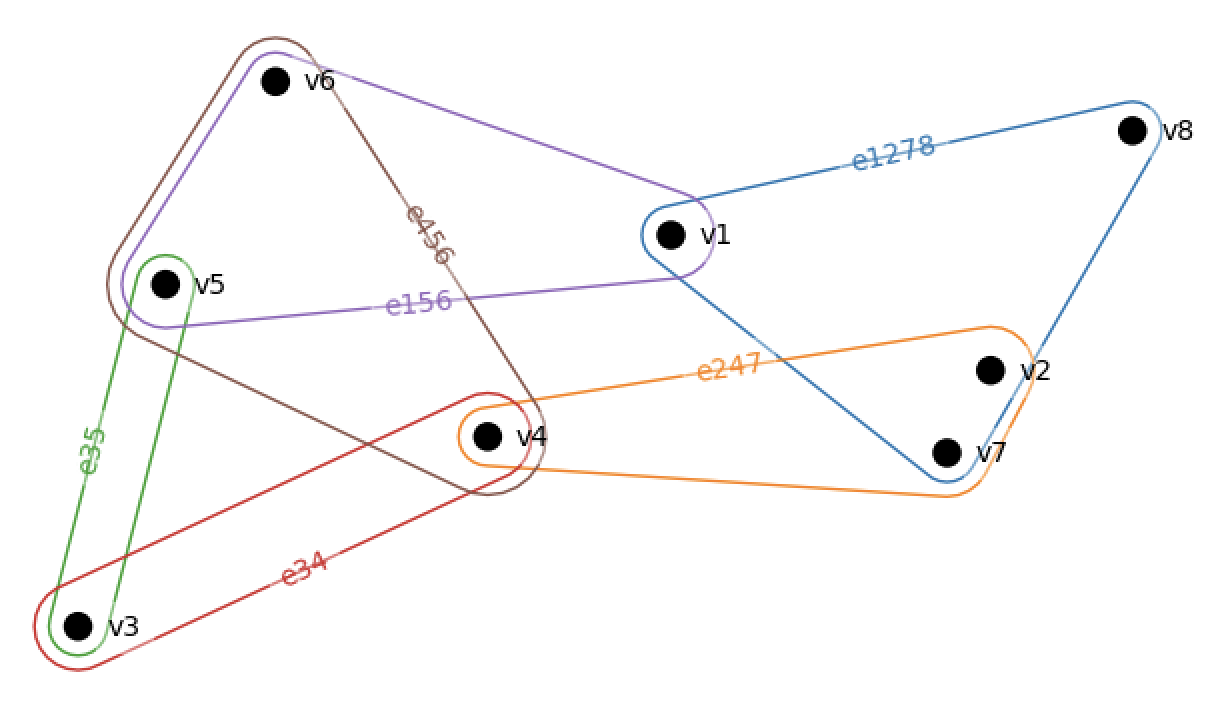}
    \caption{The hypergraph $G$ of Example~\ref{ex:running}, where $f=e_{1278}$.}
    \label{fig:running-example}
\end{figure}

\begin{example}\label{ex:running}
Consider the hypergraph $G$ in Figure~\ref{fig:running-example}, with vertices $v_1,\dots,v_8$ and hyperedges
\[
\begin{aligned}
&e_{1278}:=\{v_1,v_2,v_7,v_8\}, && e_{247}:=\{v_2,v_4,v_7\}, && e_{34}:=\{v_3,v_4\},\\
&e_{35}:=\{v_3,v_5\}, && e_{456}:=\{v_4,v_5,v_6\}, && e_{156}:=\{v_1,v_5,v_6\}.
\end{aligned}
\]
Let $f:=e_{1278}$ and $F:=\{e_{247},e_{456},e_{156}\}$.
Then $U_f=\{v_8\}$ and $C_f=\{v_1,v_2,v_7\}$.
Since $e_{247}\cap e_{456}=\{v_4\}$, $e_{456}\cap e_{156}=\{v_5,v_6\}$ and $e_{247}\cap e_{156}=\emptyset$, the intersection graph $I_H(F)$ is the path $e_{247},e_{456},e_{156}$, and it is its own unique spanning tree $T$.
Choosing the representatives $v_4$ and $v_6$, we obtain the spanning-tree inequality
\[
z_{e_{247}}+z_{e_{456}}+z_{e_{156}}-z_{v_4}-z_{v_6}-z_f+z_{v_8}\le 1.
\]
Here $H$ contains the Berge-cycle $v_1,f,v_2,e_{247},v_4,e_{456},v_6,e_{156},v_1$, which is a $\beta$-cycle.

The family $F$ can be enlarged to $\{e_{247},e_{34},e_{35},e_{456},e_{156}\}$, with $T$ the path $e_{247},e_{34},e_{35},e_{456},e_{156}$ and representatives $v_4,v_3,v_5,v_6$.
% The corresponding Berge-cycle $v_1,f,v_2,e_{247},v_4,e_{34},v_3,e_{35},v_5,e_{456},v_6,e_{156},v_1$ is not a $\gamma$-cycle, since $v_4$ and $v_5$ each belong to three of its hyperedges.
% Hence Definition~\ref{def:spanning-tree-inequality} does not require $\gamma$-cycles; however, the resulting spanning-tree inequality is not facet-defining, as we show in Section~\ref{sec:delta-extension}.
We use this larger family in Section~\ref{sec:delta-extension}, where we show that the resulting inequality does not define a facet of $P_G$.
\hfill$\diamond$
\end{example}

We are now ready to show that spanning-tree inequalities are Chv\'atal--Gomory cuts for the standard linearization.

\begin{theorem}\label{thm:tree}
Every spanning-tree inequality~\eqref{ineq:treeineq} is a Chv\'atal--Gomory cut for the standard linearization.
In particular, it is valid for $P_G$ and has Chv\'atal rank at most one.
\end{theorem}

The proof combines two inequalities obtained from the standard linearization.
The first one, \eqref{ineq:firstpart}, comes from the inequalities associated with $f$ and with the vertices of $f$, and contains $z_f$ and the variables of the vertices in $U_f$.
The second one, \eqref{ineq:secondpart}, comes from inequalities of type \deltatype{} along the edges of $T$, and contains the variables of the hyperedges in $F$ and of the representatives.
Both contain the term $\lambda\sum_{v\in C_f}z_{e_v}$ defined below, with opposite signs, so that it cancels in their sum.

\begin{proof}
Let $\lambda:=1/|C_f|$, so that $0<\lambda\le 1/2$.
For each $v\in C_f$, fix a hyperedge $e_v\in F$ with $v\in e_v$; it exists by definition of $C_f$, and the same hyperedge may be chosen for several vertices.

\emph{First inequality.}
Consider the combination
\[
(1-\lambda)\,\nuinq{f}
+\lambda\,\epsiloninq{f}
+\sum_{v\in C_f}\lambda\,\deltainq{v}{e_v}
+\sum_{w\in U_f}(1-\lambda)\,\alphainq{w}.
\]
The coefficient of $z_f$ is $-(1-\lambda)-\lambda=-1$.
Each $v\in C_f$ has coefficient $\lambda$ in $\epsiloninq{f}$ and $-\lambda$ in $\deltainq{v}{e_v}$, and each $w\in U_f$ has coefficient $\lambda$ in $\epsiloninq{f}$ and $1-\lambda$ in $\alphainq{w}$.
Hence we obtain
\begin{equation}\label{ineq:firstpart}
-z_f+\sum_{w\in U_f}z_w+\lambda\sum_{v\in C_f}z_{e_v}\le(1-\lambda)|U_f|+\lambda(|f|-1).
\end{equation}

\emph{Second inequality.}
For each $e\in F$, let $m_e:=|\{v\in C_f: e_v=e\}|$ be the number of vertices of $C_f$ whose chosen hyperedge is $e$, so that
\[
\sum_{e\in F}m_e=|C_f|
\qquad\text{and}\qquad
\sum_{e\in F}m_e z_e=\sum_{v\in C_f}z_{e_v}.
\]
Root $T$ at a hyperedge $r\in F$.
For each $e\in F\setminus\{r\}$, let $p(e)$ be the parent of $e$ in $T$.
For each $e\in F$, let $\ch(e):=\{h\in F\setminus\{r\}: p(h)=e\}$ be the set of its children, let $T_e$ be the subtree of $T$ rooted at $e$, and let $M_e:=\sum_{h\in T_e}m_h$.
Then $M_e=m_e+\sum_{c\in\ch(e)}M_c$ for every $e\in F$, and $0\le\lambda M_e\le 1$ because $M_e\le|C_f|$.
Hence the combination
\[
\sum_{e\in F\setminus\{r\}}\Bigl((1-\lambda M_e)\,\deltainq{v_{p(e)e}}{e}+\lambda M_e\,\deltainq{v_{p(e)e}}{p(e)}\Bigr)
\]
has nonnegative multipliers.
The map $e\mapsto\{p(e),e\}$ is a bijection between $F\setminus\{r\}$ and $E(T)$, so every representative appears with coefficient $-1$.
The coefficients of the variables of $F$ are
\[
\begin{aligned}
&z_e,\ e\in F\setminus\{r\}: && (1-\lambda M_e)+\lambda\sum_{c\in\ch(e)}M_c=1-\lambda m_e,\\
&z_r: && \lambda\sum_{c\in\ch(r)}M_c=\lambda\sum_{h\in F\setminus\{r\}}m_h=\lambda(|C_f|-m_r)=1-\lambda m_r,
\end{aligned}
\]
where in the second line we used that the subtrees rooted at the children of $r$ partition $F\setminus\{r\}$.
Since $\sum_{e\in F}m_e z_e=\sum_{v\in C_f}z_{e_v}$, we obtain
\begin{equation}\label{ineq:secondpart}
\sum_{e\in F}z_e-\sum_{\{f',e'\}\in E(T)}z_{v_{f'e'}}-\lambda\sum_{v\in C_f}z_{e_v}\le 0.
\end{equation}

\emph{Conclusion.}
Adding~\eqref{ineq:firstpart} and~\eqref{ineq:secondpart}, we obtain the left-hand side of~\eqref{ineq:treeineq} with right-hand side
\[
(1-\lambda)|U_f|+\lambda(|U_f|+|C_f|-1)=|U_f|+\frac{|C_f|-1}{|C_f|},
\]
where we used $|f|=|U_f|+|C_f|$ and $\lambda=1/|C_f|$.
The left-hand side has integer coefficients and, since $|C_f|\ge 2$, the right-hand side has fractional part $(|C_f|-1)/|C_f|\in(0,1)$.
Rounding it down gives~\eqref{ineq:treeineq}, which is therefore a Chv\'atal--Gomory cut for the standard linearization.
\end{proof}

If $|C_f|=1$, the combinations in the proof of Theorem~\ref{thm:tree} still have nonnegative multipliers with $\lambda=1$, and their sum is already~\eqref{ineq:treeineq}, with right-hand side $|U_f|$.
In this case~\eqref{ineq:treeineq} is implied by the standard linearization.
The next proposition shows that, when $|C_f|\ge 2$, the rounding in the proof is necessary, and it gives the largest violation of~\eqref{ineq:treeineq} by a point of the standard linearization.

\begin{proposition}\label{prop:exact-rank}
Let $t:=(|C_f|-1)/|C_f|$.
Every point that satisfies the standard linearization violates~\eqref{ineq:treeineq} by at most $t$, and there exists a point that satisfies the standard linearization and violates it by exactly $t$.
In particular, every spanning-tree inequality~\eqref{ineq:treeineq} has Chv\'atal rank exactly one.
\end{proposition}

\begin{proof}
Every point that satisfies the standard linearization satisfies the inequality obtained in the proof of Theorem~\ref{thm:tree} before rounding, whose right-hand side is $|U_f|+t$.
This proves the first statement.
For the second one, define
\[
\bar z_v:=
\begin{cases}
1 & v\in U_f,\\
t & v\in V(H)\setminus U_f,\\
0 & v\in V\setminus V(H),
\end{cases}
\qquad
\bar z_e:=
\begin{cases}
t & e\in F,\\
0 & e=f,\\
\max\bigl\{0,\ \sum_{v\in e}\bar z_v-|e|+1\bigr\} & e\in E\setminus(F\cup\{f\}).
\end{cases}
\]
All values lie in $[0,1]$, so~\eqref{ineq:alpha} and~\eqref{ineq:nu} hold.
For the other inequalities of the standard linearization:
\begin{itemize}
\item $e\in F$: no vertex of $e$ belongs to $U_f$, so every vertex of $e$ has value $t=\bar z_e$.
Hence~\eqref{ineq:delta} holds with equality, and~\eqref{ineq:epsilon} reads $(|e|-1)\,t\le |e|-1$, which holds since $t<1$.
\item $e=f$: \eqref{ineq:delta} holds since $\bar z_f=0$, and~\eqref{ineq:epsilon} reads $|U_f|+|C_f|\,t=|U_f|+|C_f|-1=|f|-1\le|f|-1$.
\item $e\in E\setminus(F\cup\{f\})$: \eqref{ineq:epsilon} holds by the definition of $\bar z_e$.
If $\bar z_e=0$, \eqref{ineq:delta} holds trivially; otherwise, for every $v\in e$, $\bar z_e=\bar z_v+\sum_{u\in e\setminus\{v\}}(\bar z_u-1)\le\bar z_v$, because $\bar z_u\le 1$.
\end{itemize}
Every representative $v_{f'e'}$ lies in $f'\cap e'$ with $f',e'\in F$, hence in $V(H)\setminus U_f$, and has value $t$.
Since $T$ has $|F|-1$ edges, the left-hand side of~\eqref{ineq:treeineq} at $\bar z$ equals
\[
|F|\,t-(|F|-1)\,t-0+|U_f|=|U_f|+t.
\]
Hence $\bar z$ violates~\eqref{ineq:treeineq} by $t>0$, so~\eqref{ineq:treeineq} is not implied by the standard linearization, and by Theorem~\ref{thm:tree} its Chv\'atal rank is exactly one.
\end{proof}

%%%%%%%%%%%%%%%%%%%%%%%%%%%%%%%%%%%%%%%%%%%%%%%%%%%%%%%%%%%%%%%%%%%%%%
%%%%%%%%%%%%%%%%%%%%%%%%%%%%%%%%%%%%%%%%%%%%%%%%%%%%%%%%%%%%%%%%%%%%%%

\section{Comparison with known families}\label{sec:comparison}

In this section we compare spanning-tree inequalities with the families of valid inequalities recalled in Section~\ref{subsec:known-inequalities}.
We show that odd $\beta$-cycle inequalities with a single negative hyperedge and a subclass of running-intersection inequalities are spanning-tree inequalities.
We then show that neither spanning-tree inequalities nor running-intersection inequalities contain the other family, and we give a facet-defining spanning-tree inequality that is not defined by any flower, running-intersection or odd $\beta$-cycle inequality.

\subsection{Odd \texorpdfstring{$\beta$}{beta}-cycle inequalities}\label{sec:connections-odd-beta}

\begin{proposition}\label{prop:odd-beta-spanning-tree}
Let $C=v_1,e_1,v_2,e_2,\ldots,v_m,e_m,v_1$ be a $\beta$-cycle that satisfies condition~(1) of Definition~\ref{def:odd-beta-cycle-inequality}, and let $E^-:=\{e_1\}$ and $E^+:=\{e_2,\ldots,e_m\}$.
Then conditions~(2)--(4) of Definition~\ref{def:odd-beta-cycle-inequality} hold, and the odd $\beta$-cycle inequality associated with $C$ and $E^-$ is the spanning-tree inequality associated with $f:=e_1$, $F:=E^+$ and the path $T=e_2,e_3,\ldots,e_m$, where the representative of the edge $\{e_i,e_{i+1}\}$ is $v_{i+1}$, for $i=2,\ldots,m-1$.
\end{proposition}

\begin{proof}
We first check that the spanning-tree inequality is well defined.
For $i=2,\ldots,m-1$, the hyperedges $e_i$ and $e_{i+1}$ both contain $v_{i+1}$, so $T$ is a path in $I_H(F)$ that visits every hyperedge of $F$.
Hence $T$ is a spanning tree of $I_H(F)$, which is therefore connected, and $v_{i+1}$ is a valid representative of the edge $\{e_i,e_{i+1}\}$.
Since a $\beta$-cycle has $m\ge 3$, the vertices $v_1\in e_m$ and $v_2\in e_2$ belong to $f\cap\bigcup_{e\in F}e$, so $|C_f|\ge 2$.

We now check conditions~(2)--(4).
Since $e_1$ is the only hyperedge in $E^-$, we have $p=1$ and $D=\{e_2,\ldots,e_m\}=E^+$.
Hence $E^+\setminus D=\emptyset$, and condition~(2) holds trivially.
Since $k=1$, there is no hyperedge $f_i$ with even index $i$, and condition~(3) holds trivially.
Every vertex of $S_1$ belongs to exactly one hyperedge of $E^-$, because $E^-$ contains only one hyperedge, so condition~(4a) holds.

Finally, we compare the two inequalities.
By definition, $S_1=e_1\setminus\bigcup_{e\in E^+}e=U_f$.
Since $C$ is a $\beta$-cycle, for $i=3,\ldots,m$ the vertex $v_i$ belongs to $e_{i-1}$ and $e_i$ and to no other hyperedge of $C$, so $v_i\notin e_1$; moreover $v_1,v_2\in e_1$.
Hence $S_2=V(C)\setminus e_1=\{v_3,\ldots,v_m\}$, which is the set of representatives of $T$.
The left-hand side of~\eqref{ineq:oddbetaineq} is therefore
\[
\sum_{v\in U_f}z_v-z_f-\sum_{\{f',e'\}\in E(T)}z_{v_{f'e'}}+\sum_{e\in F}z_e,
\]
which is the left-hand side of~\eqref{ineq:treeineq}.
On the right-hand side of~\eqref{ineq:oddbetaineq}, no index $i$ satisfies $e_i,e_{i+1}\in E^-$, since $e_2$ and $e_m$ belong to $E^+$, and $\lfloor k/2\rfloor=0$.
Hence the right-hand side is $|S_1|=|U_f|$, as in~\eqref{ineq:treeineq}.
\end{proof}

For instance, the spanning-tree inequality of Example~\ref{ex:running} is the odd $\beta$-cycle inequality associated with the $\beta$-cycle $v_1,f,v_2,e_{247},v_4,e_{456},v_6,e_{156},v_1$ and $E^-=\{f\}$: condition~(1) holds because every vertex of $G$ belongs to at most two hyperedges of this cycle.
By Proposition~\ref{prop:exact-rank}, the odd $\beta$-cycle inequalities with $|E^-|=1$ have Chv\'atal rank exactly one, while odd $\beta$-cycle inequalities in general have Chv\'atal rank at most two~\cite{DelPiaDiGregorio2021}.

\subsection{Running-intersection and flower inequalities}\label{sec:connections-running-intersection}

Recall that, in a running intersection ordering $s_1,\ldots,s_m$, the set $N(s_1)$ is empty by definition (Definition~\ref{def:running-intersection-property}).
The next proposition shows that the running-intersection inequalities in which this is the only empty set $N(s_i)$ are spanning-tree inequalities.

\begin{proposition}\label{prop:running-intersection-spanning-tree}
Consider a running-intersection inequality~\eqref{ineq:RI} with center $e_0$, neighbors $e_1,\ldots,e_m$ and running intersection ordering $e_0\cap e_1,\ldots,e_0\cap e_m$, and assume that $N(e_0\cap e_i)\neq\emptyset$ for every $i=2,\ldots,m$.
For every $i=2,\ldots,m$, let $p(i)<i$ be an index such that $N(e_0\cap e_i)\subseteq e_0\cap e_{p(i)}$, which exists by the running intersection property.
Let $f:=e_0$ and $F:=\{e_1,\ldots,e_m\}$, and let $T$ be the graph with node set $F$ and edges $\{e_i,e_{p(i)}\}$ for $i=2,\ldots,m$, where the representative of $\{e_i,e_{p(i)}\}$ is $u_i$.
If $|f\cap\bigcup_{i=1}^m e_i|\ge 2$, then~\eqref{ineq:RI} is the spanning-tree inequality associated with $f$, $F$ and $T$.
If $|f\cap\bigcup_{i=1}^m e_i|=1$, then~\eqref{ineq:RI} is implied by the standard linearization.
\end{proposition}

\begin{proof}
Let $H$ be the partial hypergraph with hyperedge set $F\cup\{f\}$, as in Definition~\ref{def:spanning-tree-inequality}.
We first show that $T$ is a spanning tree of $I_H(F)$ with valid representatives.
Let $i\in\{2,\ldots,m\}$.
By the choice of $u_i$ and of $p(i)$, we have
\[
u_i\in N(e_0\cap e_i)\subseteq (e_0\cap e_i)\cap(e_0\cap e_{p(i)})\subseteq e_i\cap e_{p(i)}.
\]
Hence $e_i\cap e_{p(i)}\neq\emptyset$, so $\{e_i,e_{p(i)}\}$ is an edge of $I_H(F)$, and $u_i$ is a valid representative for it.
Every $e_i$ with $i\ge 2$ is joined in $T$ to exactly one hyperedge with a smaller index, so starting from $e_i$ and following these edges we reach $e_1$.
Thus $T$ is connected, and since it has $m$ nodes and $m-1$ edges, it is a spanning tree of $I_H(F)$.
In particular, $I_H(F)$ is connected.

We now compare the two inequalities term by term.
The vertices of the center that belong to no neighbor are $e_0\setminus\bigcup_{i=1}^m e_i=U_f$, so the uncovered-vertex terms coincide and $n_0=|U_f|$.
The hyperedge terms $\sum_{i=1}^m z_{e_i}-z_{e_0}$ of~\eqref{ineq:RI} are $\sum_{e\in F}z_e-z_f$.
Since $N(e_0\cap e_i)\neq\emptyset$ exactly for $i=2,\ldots,m$, the negative vertex terms of~\eqref{ineq:RI} are
\[
-\sum_{i=2}^m z_{u_i}=-\sum_{\{f',e'\}\in E(T)}z_{v_{f'e'}}.
\]
Finally, $i=1$ is the only index with $N(e_0\cap e_i)=\emptyset$, so the right-hand side of~\eqref{ineq:RI} is $n_0+1-1=|U_f|$.
Hence~\eqref{ineq:RI} coincides with~\eqref{ineq:treeineq} for $f$, $F$ and $T$.
If $|C_f|=|f\cap\bigcup_{i=1}^m e_i|\ge 2$, this is a spanning-tree inequality.
If $|C_f|=1$, it is implied by the standard linearization, as observed after the proof of Theorem~\ref{thm:tree}.
\end{proof}

% Spanning-tree inequalities are more general than the running-intersection inequalities of Proposition~\ref{prop:running-intersection-spanning-tree} in two respects: the hyperedges of $F$ need not intersect $f$, and the representatives need not belong to $f$.
% Both happen in Example~\ref{ex:running}, where $e_{456}\cap f=\emptyset$ and $v_4,v_6\notin f$.
% On the other hand, running-intersection inequalities with two or more indices $i$ such that $N(e_0\cap e_i)=\emptyset$ are not covered by Proposition~\ref{prop:running-intersection-spanning-tree}.
Proposition~\ref{prop:running-intersection-spanning-tree} concerns only a part of each family.
On the one hand, not all spanning-tree inequalities are running-intersection inequalities: the hyperedges of $F$ need not intersect $f$, and the representatives need not belong to $f$.
Both happen in Example~\ref{ex:running}, where $e_{456}\cap f=\emptyset$ and $v_4,v_6\notin f$.
On the other hand, a running-intersection inequality with $m$ neighbors and two or more indices $i$ such that $N(e_0\cap e_i)=\emptyset$ is not a spanning-tree inequality: it has at most $m-2$ negative vertex terms, while a spanning-tree inequality with $|F|=m$ has $m-1$ of them.
This is the case of flower inequalities with at least two neighbors: since $f\cap e\cap e'=\emptyset$ for all distinct neighbors $e,e'$, the sets $f\cap e$ are pairwise disjoint, and $N(f\cap e)=\emptyset$ for every neighbor $e$ and every ordering.
A flower inequality with a single neighbor $e$ and $|f\cap e|\ge 2$ is instead the spanning-tree inequality with $F=\{e\}$, as observed at the beginning of Section~\ref{sec:spanning-tree-inequalities}.

\subsection{Neither family contains the other}\label{sec:non-containment}

Propositions~\ref{prop:odd-beta-spanning-tree} and~\ref{prop:running-intersection-spanning-tree} show that the families overlap.
The next proposition shows that the spanning-tree inequalities do not imply all running-intersection inequalities, and that they give facets of the multilinear polytope that are not defined by the known families.

\begin{proposition}\label{prop:non-containment}
The following hold.
\begin{enumerate}
\item[(i)] There exist a hypergraph $G$ and a flower inequality, which is also a running-intersection inequality, that defines a facet of $P_G$ and is not implied by the standard linearization together with all the spanning-tree inequalities of $G$.
\item[(ii)] There exist a hypergraph $G$ and a spanning-tree inequality that defines a facet of $P_G$ not defined by any flower, running-intersection or odd $\beta$-cycle inequality.
\end{enumerate}
\end{proposition}

\begin{figure}[htbp]
    \centering
    \includegraphics[width=0.45\textwidth]{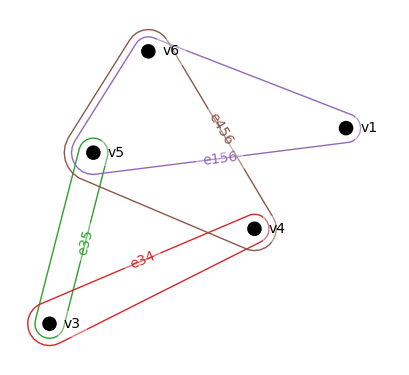}
    \caption{The hypergraph $G$ in the proof of Proposition~\ref{prop:non-containment}(ii), that is, the partial hypergraph of the hypergraph in Figure~\ref{fig:running-example} with hyperedges $e_{34}$, $e_{35}$, $e_{156}$ and $e_{456}$.
    For $f=e_{456}$ and $F=\{e_{34},e_{35},e_{156}\}$, the intersection graph $I_G(F)$ is the path $e_{34},e_{35},e_{156}$, with representatives $v_3$ and $v_5$.}
    \label{fig:new-facet}
\end{figure}

\begin{proof}
\emph{Part~(i).}
Let $G=(V,E)$ with $V=\{v_1,\dots,v_6\}$ and $E=\{f,e_1,e_2\}$, where $f=\{v_1,v_2,v_3,v_4\}$, $e_1=\{v_1,v_2,v_5\}$ and $e_2=\{v_3,v_4,v_6\}$.
Since $f\cap e_1\cap e_2=\emptyset$ and $f\setminus(e_1\cup e_2)=\emptyset$, the flower inequality with center $f$ and neighbors $e_1$ and $e_2$ (Definition~\ref{def:flower-inequality}) is
\begin{equation}\label{ineq:flower-example}
z_{e_1}+z_{e_2}-z_f\le 1.
\end{equation}
It defines a facet of $P_G$: since $e_1\cap e_2=\emptyset$, $|f\cap e_j|=2$ and $e_j\setminus f\neq\emptyset$ for $j=1,2$, the hypergraph $G$ is the one of~\cite[Example~2]{DelPiaKhajavirad2018} with $m=2$, where it is shown that every flower inequality centered at $f$ defines a facet of $P_G$.
% \SD{To be checked on~\cite{DelPiaKhajavirad2018}: is Example~2 exactly this hypergraph, that is, pairwise disjoint neighbors $e_j$ with $|f\cap e_j|=2$ and $e_j\not\subseteq f$, and does it state that every flower inequality centered at $f$ is facet-defining? If not, we prove the facet directly with $9$ affinely independent points, as in Part~(ii); we checked numerically that the face has affine rank $9=\dim P_G$.}

We now list the spanning-tree inequalities of $G$.
Let $h\in E$ denote the hyperedge playing the role of $f$ in Definition~\ref{def:spanning-tree-inequality}.
If $h=f$, then $F=\{e_1,e_2\}$ is not admissible, because $e_1\cap e_2=\emptyset$ and hence $I_H(F)$ is not connected, while $F=\{e_1\}$ and $F=\{e_2\}$ give
\[
z_{e_1}-z_f+z_{v_3}+z_{v_4}\le 2,
\qquad
z_{e_2}-z_f+z_{v_1}+z_{v_2}\le 2.
\]
If $h=e_1$, then $F\subseteq\{f,e_2\}$, and $F=\{e_2\}$ is not admissible, since $e_1\cap e_2=\emptyset$ gives $C_{e_1}=\emptyset$.
For $F=\{f\}$ and $F=\{f,e_2\}$ we have $C_{e_1}=\{v_1,v_2\}$ and $U_{e_1}=\{v_5\}$; in the second case the only edge of the tree is $\{f,e_2\}$, with representative $u\in f\cap e_2=\{v_3,v_4\}$.
This gives
\[
z_f-z_{e_1}+z_{v_5}\le 1,
\qquad
z_f+z_{e_2}-z_u-z_{e_1}+z_{v_5}\le 1
\quad (u\in\{v_3,v_4\}).
\]
The case $h=e_2$ is symmetric, exchanging $e_1$ with $e_2$, $v_1,v_2$ with $v_3,v_4$, and $v_5$ with $v_6$.

Consider the point $\bar z$ with $\bar z_{v_1}=\bar z_{v_2}=\bar z_{v_3}=\bar z_{v_4}=\bar z_{e_1}=\bar z_{e_2}=2/3$, $\bar z_{v_5}=\bar z_{v_6}=1$ and $\bar z_f=0$.
It satisfies the standard linearization: the inequalities~\eqref{ineq:alpha} and~\eqref{ineq:nu} clearly hold, the inequalities~\eqref{ineq:delta} hold because the value of each hyperedge is at most that of each of its vertices, and the inequalities~\eqref{ineq:epsilon} read $8/3\le 3$ for $f$ and $5/3\le 2$ for $e_1$ and $e_2$.
It also satisfies all the spanning-tree inequalities of $G$: the two with $h=f$ hold with equality, $2/3-0+2/3+2/3=2$, and all the others have left-hand side $0-2/3+1=0+2/3-2/3-2/3+1=1/3\le 1$.
However, $\bar z$ violates~\eqref{ineq:flower-example}, since $\bar z_{e_1}+\bar z_{e_2}-\bar z_f=4/3>1$.

\emph{Part~(ii).}
Let $G=(V,E)$ be the hypergraph in Figure~\ref{fig:new-facet}, with $V=\{v_1,v_3,v_4,v_5,v_6\}$ and $E=\{e_{34},e_{35},e_{156},e_{456}\}$, that is, the partial hypergraph of the hypergraph of Example~\ref{ex:running} with these four hyperedges.
Take $f=e_{456}$ and $F=\{e_{34},e_{35},e_{156}\}$.
Since $e_{34}\cap e_{35}=\{v_3\}$, $e_{35}\cap e_{156}=\{v_5\}$ and $e_{34}\cap e_{156}=\emptyset$, the intersection graph $I_G(F)$ is the path $e_{34},e_{35},e_{156}$; we take $T=I_G(F)$, with representatives $v_3$ and $v_5$.
Moreover, $C_f=\{v_4,v_5,v_6\}$ and $U_f=\emptyset$, so the spanning-tree inequality~\eqref{ineq:treeineq} is
\begin{equation}\label{ineq:new-facet}
z_{e_{34}}+z_{e_{35}}+z_{e_{156}}-z_{v_3}-z_{v_5}-z_{e_{456}}\le 0.
\end{equation}

Inequality~\eqref{ineq:new-facet} defines a facet of $P_G$.
Indeed, $P_G$ is full-dimensional~\cite[Proposition~1]{DelPiaKhajavirad2016}, of dimension $|V|+|E|=9$.
A binary point of $P_G$ is determined by the set $S\subseteq V$ of vertices with $z_v=1$, since then $z_e=1$ if and only if $e\subseteq S$.
Let $p^1,\dots,p^9$ be the points given by the sets
\[
\emptyset,\ \{v_1\},\ \{v_4\},\ \{v_6\},\ \{v_3,v_4\},\ \{v_1,v_5,v_6\},\ \{v_3,v_4,v_5\},\ \{v_1,v_3,v_5,v_6\},\ V,
\]
respectively.
Each of them satisfies~\eqref{ineq:new-facet} with equality; for instance, for $S=\{v_3,v_4,v_5\}$ exactly $e_{34}$ and $e_{35}$ are contained in $S$, and the left-hand side is $1+1-1-1=0$.
Since $p^1=0$, these points are affinely independent if and only if $p^2,\dots,p^9$ are linearly independent.
Let $\sum_{i=2}^9\lambda_i p^i=0$.
The coordinate $z_{e_{456}}$ is nonzero only in $p^9$, so $\lambda_9=0$.
The coordinates $z_{e_{34}}$, $z_{e_{35}}$, $z_{e_{156}}$ and $z_{v_3}$ then give $\lambda_5+\lambda_7=0$, $\lambda_7+\lambda_8=0$, $\lambda_6+\lambda_8=0$ and $\lambda_5+\lambda_7+\lambda_8=0$, hence $\lambda_5=\lambda_6=\lambda_7=\lambda_8=0$, and the coordinates $z_{v_1}$, $z_{v_4}$ and $z_{v_6}$ give $\lambda_2=\lambda_3=\lambda_4=0$.

Finally, this facet is not defined by any flower, running-intersection or odd $\beta$-cycle inequality.
Since $P_G$ is full-dimensional, two valid inequalities define the same facet of $P_G$ only if one is a positive multiple of the other, and hence only if their coefficients have the same signs.
In~\eqref{ineq:new-facet}, the only hyperedge variable with a negative coefficient is $z_{e_{456}}$, the vertex variable $z_{v_3}$ has a negative coefficient although $v_3\notin e_{456}$, and all four hyperedge variables have a nonzero coefficient.
In a flower inequality, no vertex variable has a negative coefficient.
In a running-intersection inequality, the only hyperedge variable with a negative coefficient is that of the center, and every vertex variable with a negative coefficient corresponds to a vertex of the center; here the center would be $e_{456}$, but $v_3\notin e_{456}$.
In an odd $\beta$-cycle inequality associated with a $\beta$-cycle $C$, the hyperedge variables with a nonzero coefficient are exactly those of the hyperedges of $C$, and by condition~(1) of Definition~\ref{def:odd-beta-cycle-inequality} every vertex belongs to at most two hyperedges of $C$; here $C$ would contain all four hyperedges of $G$, but $v_5$ belongs to $e_{35}$, $e_{156}$ and $e_{456}$.
Since simple odd $\beta$-cycle inequalities~\cite{DelPiaWalter2024} are odd $\beta$-cycle inequalities, the same holds for them.
\end{proof}

%%%%%%%%%%%%%%%%%%%%%%%%%%%%%%%%%%%%%%%%%%%%%%%%%%%%%%%%%%%%%%%%%%%%%%
%%%%%%%%%%%%%%%%%%%%%%%%%%%%%%%%%%%%%%%%%%%%%%%%%%%%%%%%%%%%%%%%%%%%%%

\section{Dominance among spanning-tree inequalities}\label{sec:dominance}

Spanning-tree inequalities form a large family: for a fixed hyperedge $f$, one chooses the family $F$, the spanning tree $T$ and the representatives.
In this section we study which hyperedges are worth including in $F$.
To stress the dependence on $F$, we write $U_f(F)$ and $C_f(F)$ for the sets $U_f$ and $C_f$ of Definition~\ref{def:spanning-tree-inequality}, and we refer to the spanning-tree inequality associated with $f$, $F$ and $T$ as the inequality of $(f,F,T)$.
For a hyperedge $e$, we call $e\cap f$ the \emph{trace} of $e$ on $f$, so that $C_f(F)$ is the union of the traces of the hyperedges of $F$.

The answer depends on the traces of the hyperedges that are added.
In Section~\ref{sec:delta-extension} we show that adding hyperedges whose traces are contained in $C_f(F)$, that is, whose vertices in $f$ already belong to some hyperedge of $F$, is never useful: the inequality obtained is the sum of the original one and inequalities of type \deltatype.
In Section~\ref{sec:epsilon-extension} we show that adding a hyperedge that consists of uncovered vertices of $f$ and of one vertex shared with a hyperedge of $F$ is always useful: the original inequality is the sum of the extended one and an inequality of type \epsilontype.
% In both cases the dominated inequality is not facet-defining, and its violation by a point that satisfies the standard linearization is at most that of the dominating one.
These relations give necessary conditions for a spanning-tree inequality to be facet-defining, which can be checked directly on the hypergraph (Corollary~\ref{cor:facet-necessary}), and they show that some sets $F$ can be ignored in the separation problem without missing a violated inequality (Section~\ref{sec:separation-spanning-tree}).
% Hence these relations give necessary conditions for a spanning-tree inequality to be facet-defining, which can be checked directly on the hypergraph (Corollary~\ref{cor:facet-necessary}), and they allow us to restrict the search in the separation problem (Section~\ref{sec:separation-spanning-tree}).

Both results rely on the following well-known fact.
The polytope $P_G$ is full-dimensional~\cite[Proposition~1]{DelPiaKhajavirad2016}, so its facet-defining inequalities are unique up to positive scaling.
If a valid inequality is the sum of two valid inequalities, the face that it defines is the intersection of the faces defined by the two.
Hence, if the two inequalities have nonzero left-hand sides and are not positive multiples of each other, their sum does not define a facet of $P_G$.

\subsection{Hyperedges that are not worth adding}\label{sec:delta-extension}

Example~\ref{ex:running} already shows the phenomenon.
The inequality with the larger family $\{e_{247},e_{34},e_{35},e_{456},e_{156}\}$ is the inequality with $F=\{e_{247},e_{456},e_{156}\}$ plus the two terms $z_{e_{34}}-z_{v_3}$ and $z_{e_{35}}-z_{v_5}$, that is, plus $\deltainq{v_3}{e_{34}}$ and $\deltainq{v_5}{e_{35}}$.
The hyperedges $e_{34}$ and $e_{35}$ cover no vertex of $f$, and they are not attached as leaves: they are inserted inside the edge $\{e_{247},e_{456}\}$ of the tree.
The next definition covers both this situation and the addition of leaves.

\begin{definition}[\deltatype-extension]\label{def:delta_extension}
Let $(f,F,T)$ and $(f,F',T')$ satisfy the assumptions of Definition~\ref{def:spanning-tree-inequality}.
We say that $(f,F',T')$ is a \emph{\deltatype-extension} of $(f,F,T)$ if
\begin{enumerate}
\item $F\subsetneq F'$;
\item $U_f(F')=U_f(F)$, that is, the trace of every hyperedge of $F'\setminus F$ is contained in $C_f(F)$;
\item for every $g\in F'\setminus F$ there is a vertex $w_g\in g$ such that the multiset of the representatives of $T'$ consists of the representatives of $T$ together with the vertices $w_g$, for $g\in F'\setminus F$.
\end{enumerate}
\end{definition}

Two basic cases are the following.
In the first one, $T'$ is obtained from $T$ by attaching a new hyperedge $g$ as a leaf adjacent to some $h\in F$, with representative $w_g\in g\cap h$.
In the second one, $T'$ is obtained from $T$ by replacing an edge $\{a,b\}$ with representative $v$ by a path $a,g_1,\ldots,g_k,b$ of new hyperedges, where the edge $\{a,g_1\}$ keeps the representative $v$, so that $v\in g_1$ is required, and the representative $w_{g_i}$ of the edge joining $g_i$ to the next node of the path belongs to $g_i$.

\begin{proposition}\label{prop:delta_extension_dominance}
Let $(f,F',T')$ be a \deltatype-extension of $(f,F,T)$.
Then the inequality of $(f,F',T')$ is the sum of the inequality of $(f,F,T)$ and of the inequalities $\deltainq{w_g}{g}$, for $g\in F'\setminus F$.
Consequently, the inequality of $(f,F',T')$ does not define a facet of $P_G$. %, and every point that satisfies the standard linearization violates it by at most as much as the inequality of $(f,F,T)$.
Moreover, if a point that satisfies the standard linearization violates the inequality of $(f,F',T')$, then it violates the inequality of $(f,F,T)$ by at least the same amount.
\end{proposition}

\begin{proof}
By conditions~(2) and~(3) of Definition~\ref{def:delta_extension}, the left-hand side of the inequality of $(f,F',T')$ is
\[
\sum_{e\in F}z_e+\sum_{g\in F'\setminus F}z_g-\sum_{\{f',e'\}\in E(T)}z_{v_{f'e'}}-\sum_{g\in F'\setminus F}z_{w_g}-z_f+\sum_{v\in U_f(F)}z_v,
\]
and its right-hand side is $|U_f(F')|=|U_f(F)|$.
This is the inequality of $(f,F,T)$ plus the sum of the inequalities $z_g-z_{w_g}\le 0$, which are the inequalities $\deltainq{w_g}{g}$ because $w_g\in g$.
The inequality of $(f,F,T)$ has coefficient $-1$ on $z_f$, while the sum of the inequalities $\deltainq{w_g}{g}$ is nonzero and has coefficient $0$ on $z_f$, since $f\notin F'$.
Hence the two are not positive multiples of each other, and the inequality of $(f,F',T')$ does not define a facet of $P_G$.
Finally, a point $\bar z$ that satisfies the standard linearization satisfies $\bar z_g-\bar z_{w_g}\le 0$ for every $g\in F'\setminus F$, so the violation of the inequality of $(f,F',T')$ at $\bar z$ is at most that of the inequality of $(f,F,T)$.
\end{proof}

\begin{figure}[htbp]
\centering
\begin{minipage}[t]{0.48\textwidth}
    \centering
    \includegraphics[width=\linewidth]{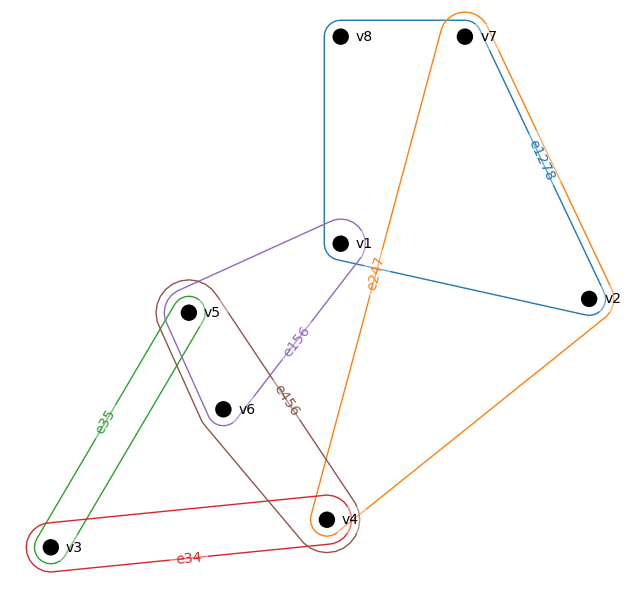}

    \vspace{0.3em}
    \small
    (a) $F=\{e_{247},e_{34},e_{35},e_{456},e_{156}\}$.
\end{minipage}
\hfill
\begin{minipage}[t]{0.48\textwidth}
    \centering
    \includegraphics[width=\linewidth]{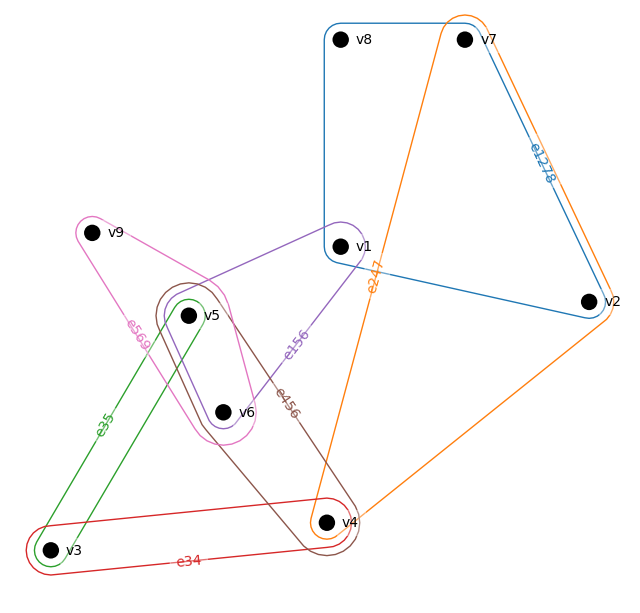}

    \vspace{0.3em}
    \small
    (b) $F'=F\cup\{e_{569}\}$.
\end{minipage}
\caption{A \deltatype-extension of the first type, on the hypergraph of Example~\ref{ex:running} with the additional vertex $v_9$ and hyperedge $e_{569}=\{v_5,v_6,v_9\}$.
Here $f=e_{1278}$.
On the left, $T$ is the path $e_{247},e_{34},e_{35},e_{456},e_{156}$ with representatives $v_4,v_3,v_5,v_6$, as in Example~\ref{ex:running}.
On the right, $e_{569}$, whose trace on $f$ is empty, is attached as a leaf adjacent to $e_{456}$, with representative $v_6$.
The inequality on the right is the sum of the one on the left and of $\deltainq{v_6}{e_{569}}$.}
\label{fig:delta-extension-example}
\end{figure}

Both cases above occur in our examples.
The inequality with the larger family in Example~\ref{ex:running} is a \deltatype-extension of the one with $F=\{e_{247},e_{456},e_{156}\}$ of the second type: the edge $\{e_{247},e_{456}\}$ with representative $v_4$ is replaced by the path $e_{247},e_{34},e_{35},e_{456}$ with representatives $v_4,v_3,v_5$, and the new hyperedges $e_{34}$ and $e_{35}$ have empty traces on $f$.
By Proposition~\ref{prop:delta_extension_dominance}, it does not define a facet.
Figure~\ref{fig:delta-extension-example} shows an extension of the first type.

\subsection{Hyperedges that are always worth adding}\label{sec:epsilon-extension}

\begin{definition}[\epsilontype-extension]\label{def:epsilon_extension}
Let $(f,F,T)$ satisfy the assumptions of Definition~\ref{def:spanning-tree-inequality}.
Let $g\in E\setminus(F\cup\{f\})$, $h\in F$ and $w\in g\cap h$, let $F^+:=F\cup\{g\}$, and let $T^+$ be obtained from $T$ by attaching $g$ as a leaf adjacent to $h$, with representative $w$.
We say that $(f,F^+,T^+)$ is an \emph{\epsilontype-extension} of $(f,F,T)$ if every vertex of $g\setminus\{w\}$ belongs to $f$ and to no hyperedge of $F$, that is, $g\setminus\{w\}\subseteq U_f(F)$.
\end{definition}

In words, $g$ consists of uncovered vertices of $f$ together with one vertex shared with a hyperedge of $F$, and adding $g$ to $F$ covers these vertices.
Since $w\in g\cap h$, the tree $T^+$ is a spanning tree of the intersection graph of $F^+$, and $C_f(F^+)\supseteq C_f(F)$ has at least two vertices.
Hence $(f,F^+,T^+)$ satisfies the assumptions of Definition~\ref{def:spanning-tree-inequality}.

\begin{proposition}\label{prop:epsilon_extension}
Let $(f,F^+,T^+)$ be an \epsilontype-extension of $(f,F,T)$, and let $g$ and $w$ be as in Definition~\ref{def:epsilon_extension}.
Then the inequality of $(f,F,T)$ is the sum of the inequality of $(f,F^+,T^+)$ and of $\epsiloninq{g}$.
Consequently, the inequality of $(f,F,T)$ does not define a facet of $P_G$. %, and every point that satisfies the standard linearization violates it by at most as much as the inequality of $(f,F^+,T^+)$.
Moreover, if a point that satisfies the standard linearization violates the inequality of $(f,F,T)$, then it violates the inequality of $(f,F^+,T^+)$ by at least the same amount.
\end{proposition}

\begin{proof}
We compare the four terms of the two inequalities.
First, $\sum_{e\in F}z_e=\sum_{e\in F^+}z_e-z_g$.
Second, the representatives of $T$ are those of $T^+$ except $w$, so the sum over the representatives of $T$ is the one over the representatives of $T^+$ minus $z_w$.
Third, the vertex $w$ belongs to $h\in F$, so $w\notin U_f(F)$, and since $g\setminus\{w\}\subseteq U_f(F)$, the set $U_f(F)$ is the disjoint union of $U_f(F^+)$ and $g\setminus\{w\}$.
Hence $\sum_{u\in U_f(F)}z_u=\sum_{u\in U_f(F^+)}z_u+\sum_{u\in g\setminus\{w\}}z_u$ and $|U_f(F)|=|U_f(F^+)|+|g|-1$.
Fourth, the term $-z_f$ is unchanged.
Putting these together, the inequality of $(f,F,T)$ reads
\[
\Bigl(\sum_{e\in F^+}z_e-\sum_{\{f',e'\}\in E(T^+)}z_{v_{f'e'}}-z_f+\sum_{u\in U_f(F^+)}z_u\Bigr)+\Bigl(z_w+\sum_{u\in g\setminus\{w\}}z_u-z_g\Bigr)\le |U_f(F^+)|+|g|-1,
\]
which is the sum of the inequality of $(f,F^+,T^+)$ and of $\epsiloninq{g}$: $\sum_{v\in g}z_v-z_g\le|g|-1$.
As in the proof of Proposition~\ref{prop:delta_extension_dominance}, the two inequalities have coefficients $-1$ and $0$ on $z_f$, so they are not positive multiples of each other, and the inequality of $(f,F,T)$ does not define a facet of $P_G$.
Finally, a point $\bar z$ that satisfies the standard linearization satisfies $\epsiloninq{g}$, so the violation of the inequality of $(f,F,T)$ at $\bar z$ is at most that of the inequality of $(f,F^+,T^+)$.
\end{proof}

\begin{figure}[htbp]
\centering
\begin{minipage}[t]{0.48\textwidth}
    \centering
    \includegraphics[width=\linewidth]{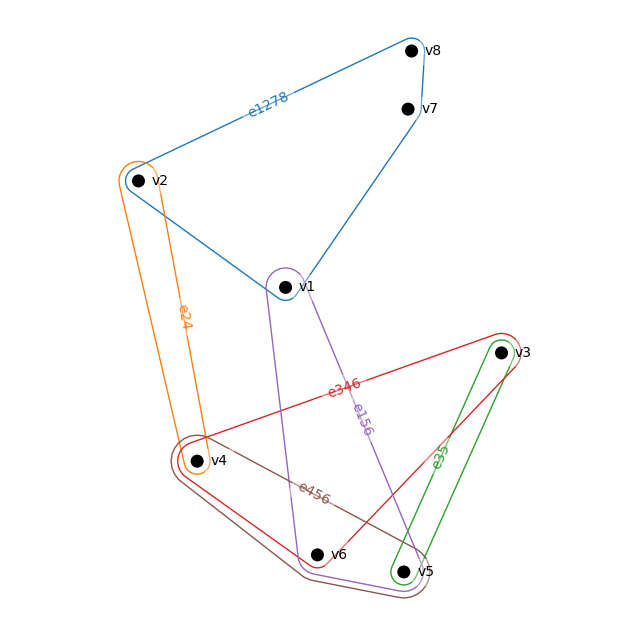}

    \vspace{0.3em}
    \small
    (a) $F=\{e_{24},e_{346},e_{35},e_{156},e_{456}\}$.
\end{minipage}
\hfill
\begin{minipage}[t]{0.48\textwidth}
    \centering
    \includegraphics[width=\linewidth]{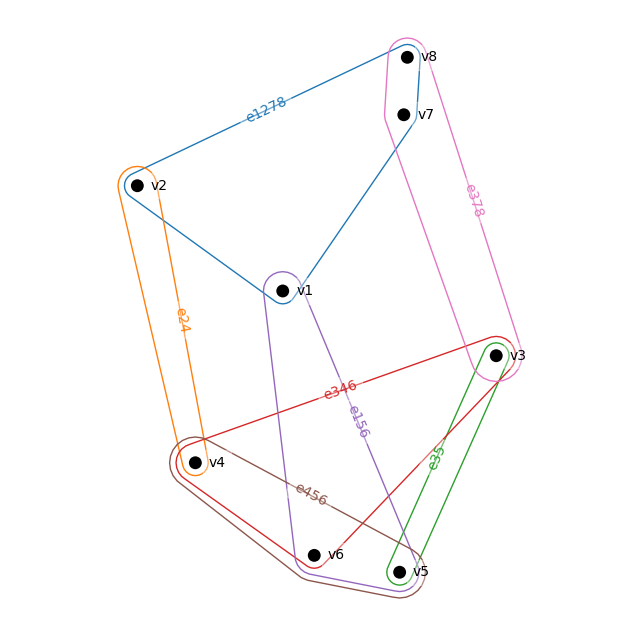}

    \vspace{0.3em}
    \small
    (b) $F^+=F\cup\{e_{378}\}$.
\end{minipage}
\caption{An \epsilontype-extension.
Here $f=e_{1278}$.
On the left, $T$ is the path $e_{24},e_{346},e_{35},e_{156},e_{456}$, with representatives $v_4,v_3,v_5,v_6$, and $U_f(F)=\{v_7,v_8\}$.
On the right, $g=e_{378}$ is attached as a leaf adjacent to $h=e_{346}$, with representative $w=v_3$; the other vertices of $g$, namely $v_7$ and $v_8$, are the uncovered vertices of $f$ on the left.
The inequality on the left is the sum of the one on the right and of $\epsiloninq{e_{378}}$.}
\label{fig:epsilon-extension-example}
\end{figure}

% We remark that the argument uses the variable $z_g$, so it applies to the multilinear polytope of a hypergraph that contains $g$.
% The inequality of $(f,F,T)$ is also valid for the multilinear polytope of the partial hypergraph obtained by deleting $g$, and there Proposition~\ref{prop:epsilon_extension} says nothing.
We remark that whether a spanning-tree inequality defines a facet depends on the other hyperedges of $G$.
For instance, let $f=\{v_1,v_2,v_3\}$, $e=\{v_1,v_2\}$ and $F=\{e\}$.
The inequality $z_e+z_{v_3}-z_f\le 1$ defines a facet of $P_G$ if $E=\{f,e\}$, but not if we add the hyperedge $g=\{v_2,v_3\}$: in that case it is the sum of $z_e+z_g-z_{v_2}-z_f\le 0$, which is the inequality of an \epsilontype-extension, and of $\epsiloninq{g}$.
Figure~\ref{fig:epsilon-extension-example} shows a larger example.
% Figure~\ref{fig:epsilon-extension-example} shows an example.

\subsection{Consequences}

Reading Propositions~\ref{prop:delta_extension_dominance} and~\ref{prop:epsilon_extension} from the point of view of a single spanning-tree inequality gives the following necessary conditions.
% We say that a vertex of $\ell\cap f$, for $\ell\in F$, is \emph{private} if it belongs to no other hyperedge of $F$.
For $\ell\in F$, a \emph{private vertex} of $\ell$ is a vertex of $\ell\cap f$ that belongs to no other hyperedge of $F$.
In other words, it is a vertex of $f$ that is covered only by $\ell$.

\begin{corollary}\label{cor:facet-necessary}
Let $(f,F,T)$ satisfy the assumptions of Definition~\ref{def:spanning-tree-inequality}, and assume that its inequality defines a facet of $P_G$.
Then
\begin{enumerate}
\item[(N1)] if $|F|\ge 2$, every leaf of $T$ has a private vertex;
\item[(N2)] $(f,F,T)$ admits no \epsilontype-extension, that is, there are no hyperedge $g\in E\setminus(F\cup\{f\})$, hyperedge $h\in F$ and vertex $w\in g\cap h$ such that $g\setminus\{w\}\subseteq U_f(F)$.
\end{enumerate}
Moreover, $(f,F,T)$ is not a \deltatype-extension of another triple that satisfies the assumptions of Definition~\ref{def:spanning-tree-inequality}, and (N1) is a special case of this condition.
\end{corollary}

\begin{proof}
Condition~(N2) follows from Proposition~\ref{prop:epsilon_extension}, and the last statement from Proposition~\ref{prop:delta_extension_dominance}; we show that (N1) is a special case of the last statement.

Suppose that a leaf $\ell$ of $T$ has no private vertex, and let $p$ be its neighbor in $T$.
Then the trace of $\ell$ is contained in $C_f(F\setminus\{\ell\})$, so $C_f(F\setminus\{\ell\})=C_f(F)$ has at least two vertices.
The tree obtained from $T$ by deleting $\ell$ is a spanning tree of the intersection graph of $F\setminus\{\ell\}$, so $(f,F\setminus\{\ell\},T-\ell)$ satisfies the assumptions of Definition~\ref{def:spanning-tree-inequality}, and $(f,F,T)$ is a \deltatype-extension of it of the first type, with $w_\ell:=v_{\ell p}$.
\end{proof}

%The conditions are easy to check on our examples, which cover the different cases.
% \SD{Giovanni: the proposition below is new and answers the question that we had left open in the conclusion. Please check the statement and the proof. The example after it is yours, moved here from the conclusion.} \GD{Checked, seems correct to me}

\begin{proposition}\label{prop:gamma-cycle}
Let $(f,F,T)$ satisfy the assumptions of Definition~\ref{def:spanning-tree-inequality} with $|F|\ge 2$, and assume that every leaf of $T$ has a private vertex.
Then the partial hypergraph with hyperedges $F\cup\{f\}$ contains a $\gamma$-cycle through $f$.
In particular, this holds if the inequality of $(f,F,T)$ defines a facet of $P_G$.
\end{proposition}

\begin{proof}
The last statement follows from the first one and from condition~(N1) of Corollary~\ref{cor:facet-necessary}.

The nodes of $T$ are the hyperedges of $F$; since $|F|\ge 2$, the tree $T$ has at least two nodes, and hence two distinct leaves $\ell$ and $\ell'$.
Let $g_1,\dots,g_k$ be a shortest path in $I_H(F)$ from $g_1=\ell$ to $g_k=\ell'$, so that $k\ge 2$.
By assumption, both $\ell$ and $\ell'$ have a private vertex; let $w_0$ be a private vertex of $\ell$ and $w_k$ a private vertex of $\ell'$.
For $i=1,\dots,k-1$, let $w_i\in g_i\cap g_{i+1}$.
Since the path is shortest, $g_i\cap g_j=\emptyset$ whenever $|i-j|\ge 2$.
Hence, among $g_1,\dots,g_k$, the vertex $w_i$ belongs exactly to $g_i$ and $g_{i+1}$ for $i=1,\dots,k-1$, while $w_0$ belongs only to $g_1$ and $w_k$ only to $g_k$.
In particular, $w_0,\dots,w_k$ are distinct.

Suppose first that there are indices $a<b$ with $b-a\ge 2$ such that $w_a,w_b\in f$ and $w_i\notin f$ for $a<i<b$.
Then $w_a,g_{a+1},w_{a+1},\dots,g_b,w_b,f,w_a$ is a Berge-cycle of length $b-a+1\ge 3$ in which every vertex belongs to exactly two hyperedges of the cycle, that is, a $\beta$-cycle.

Otherwise, since $w_0,w_k\in f$, all the vertices $w_0,\dots,w_k$ belong to $f$.
Then $w_1,g_2,w_2,f,w_0,g_1,w_1$ is a Berge-cycle of length three.
The vertex $w_2$ belongs to $g_2$ and $f$ but not to $g_1$, and $w_0$ belongs to $f$ and $g_1$ but not to $g_2$, so this is a $\gamma$-cycle.
\end{proof}

For facet-defining inequalities, the existence of a $\gamma$-cycle,
not necessarily through $f$, also follows from known results.
If the inequality of $(f,F,T)$ defines a facet of $P_G$, then it also
defines a facet of $P_H$~\cite[Proposition~6]{DelPiaKhajavirad2016}.
If $H$ were $\gamma$-acyclic, then this inequality would be a positive
multiple of an inequality of the standard linearization or of a flower
inequality~\cite[Theorem~14]{DelPiaKhajavirad2018}.
This is impossible for $|F|\ge 2$: the inequalities of the standard
linearization contain at most one hyperedge variable, and in a flower
inequality no vertex variable has a negative coefficient.
The $\gamma$-cycle of Proposition~\ref{prop:gamma-cycle} need not
contain all the hyperedges of $F$.
For instance, let $G$ have the hyperedges $f:=\{v_1,v_2,v_3,v_4\}$,
$e_{13}:=\{v_1,v_3\}$, $e_{14}:=\{v_1,v_4\}$ and
$e_{24}:=\{v_2,v_4\}$, and let $F:=\{e_{13},e_{14},e_{24}\}$.
The spanning-tree inequality
$z_{e_{13}}+z_{e_{14}}+z_{e_{24}}-z_{v_1}-z_{v_4}-z_f\le 0$ defines a
facet of $P_G$, as one can check by enumerating the $2^4$ binary
points of $P_G$.
The only Berge-cycle that contains all the hyperedges of
$F\cup\{f\}$, namely
$v_3,e_{13},v_1,e_{14},v_4,e_{24},v_2,f,v_3$, is not a
$\gamma$-cycle, since $v_1$ and $v_4$ belong to three of its
hyperedges, while $v_1,e_{14},v_4,f,v_3,e_{13},v_1$ is a
$\gamma$-cycle.
Moreover, the existence of a $\gamma$-cycle through $f$ is not
sufficient for a facet: the inequality with the larger family in
Example~\ref{ex:running} does not define a facet, although
$F\cup\{f\}$ contains the hyperedges of the $\beta$-cycle given there.

The conditions of Corollary~\ref{cor:facet-necessary} are easy to
check on our examples, which cover the different cases.
The facet-defining inequality~\eqref{ineq:new-facet} of
Proposition~\ref{prop:non-containment} satisfies (N1), since its
leaves $e_{34}$ and $e_{156}$ have the private vertices $v_4$ and
$v_6$, and it satisfies (N2), since the hypergraph considered there
has no other hyperedge.
The inequality on the right of
Figure~\ref{fig:delta-extension-example} violates (N1): the leaf
$e_{569}$ has an empty trace, hence no private vertex.
With the path $T$ of Example~\ref{ex:running}, the inequality with the
larger family satisfies (N1), since its leaves $e_{247}$ and
$e_{156}$ have the private vertices $v_2$ and $v_1$.
However, this triple is a \deltatype-extension of the second type, so
it is excluded by the last statement of
Corollary~\ref{cor:facet-necessary}.
The same inequality is also obtained from other spanning trees of the
intersection graph, for instance the path
$e_{247},e_{34},e_{35},e_{156},e_{456}$ with representatives
$v_4,v_3,v_5,v_6$, whose leaf $e_{456}$ has no private vertex.
The inequality on the left of
Figure~\ref{fig:epsilon-extension-example} violates (N2), with
$g=e_{378}$, $h=e_{346}$ and $w=v_3$.
Finally, the inequality of Example~\ref{ex:running} with
$F=\{e_{247},e_{456},e_{156}\}$ satisfies both conditions: its leaves
$e_{247}$ and $e_{156}$ have private vertices, and the only
hyperedges outside $F\cup\{f\}$ are $e_{34}$ and $e_{35}$, which both
contain $v_3\notin U_f(F)=\{v_8\}$ in addition to the vertex that they
share with a hyperedge of $F$.
This inequality defines a facet of $P_G$, and so does the one obtained
by choosing $v_5$ instead of $v_6$ as the representative of the edge
$\{e_{456},e_{156}\}$: each of them is satisfied with equality by
$14=\dim P_G$ affinely independent binary points of $P_G$, as we
verified by enumerating the $2^8$ binary points and, independently, by
computing all the facets of $P_G$ with PORTA~\cite{PORTA}.

We enumerated all the triples $(f,F,T)$ of the hypergraph of
Example~\ref{ex:running} that satisfy the assumptions of
Definition~\ref{def:spanning-tree-inequality}, with all choices of
representatives.
They give $138$ distinct spanning-tree inequalities, of which $18$
define facets of $P_G$.
Of the other $120$, Corollary~\ref{cor:facet-necessary} excludes
$114$: each of them is obtained from some triple that violates (N1),
and $3$ of them also from a triple that violates (N2).
The remaining $6$ are obtained only from triples that satisfy all the
conditions of Corollary~\ref{cor:facet-necessary}, which are therefore
not sufficient.
Each of them is the sum of two facet-defining spanning-tree
inequalities, in which the variable $z_{e_{456}}$ has opposite signs
and cancels.
For instance, the inequality with $f=e_{35}$,
$F=\{e_{1278},e_{247},e_{34},e_{156}\}$ and representatives
$v_2,v_1,v_4$ is the sum of the one with $f=e_{35}$,
$F=\{e_{34},e_{456}\}$ and representative $v_4$, and of the one with
$f=e_{456}$, $F=\{e_{1278},e_{247},e_{156}\}$ and representatives
$v_2,v_1$.

%%%%%%%%%%%%%%%%%%%%%%%%%%%%%%%%%%%%%%%%%%%%%%%%%%%%%%%%%%%%%%%%%%%%%%
%%%%%%%%%%%%%%%%%%%%%%%%%%%%%%%%%%%%%%%%%%%%%%%%%%%%%%%%%%%%%%%%%%%%%%

\section{Separation}\label{sec:separation-spanning-tree}

In this section we study the separation problem for spanning-tree inequalities: given a point $\bar z$, find a spanning-tree inequality violated by $\bar z$, or conclude that none exists.
Throughout, $\bar z\in\mathbb{R}^{V\cup E}$ is a point that satisfies the standard linearization.
For a triple $(f,F,T)$ that satisfies the assumptions of Definition~\ref{def:spanning-tree-inequality}, the violation of~\eqref{ineq:treeineq} at $\bar z$ is
\begin{equation}\label{eq:psi2}
\psi(f,F,T;\bar z):=\sum_{e\in F}\bar z_e-\sum_{\{f',e'\}\in E(T)}\bar z_{v_{f'e'}}-\bar z_f+\sum_{v\in U_f}(\bar z_v-1).
\end{equation}
Each uncovered vertex $v$ contributes $\bar z_v-1\le 0$, and by Proposition~\ref{prop:exact-rank} we have $\psi(f,F,T;\bar z)\le(|C_f|-1)/|C_f|<1$.

We first show that, for fixed $f$ and $F$, the best tree and representatives are given by a minimum-weight spanning tree (Proposition~\ref{prop:mst}).
The number of pairs $(f,F)$ is exponential in $|E|$, but for every fixed $k$ the spanning-tree inequalities with $|F|\le k$ can be separated in polynomial time (Proposition~\ref{prop:sep-poly}).
Finally, in Section~\ref{subsec:separation-outer} we give the rules that our implementation uses to discard most pairs $(f,F)$ before any spanning tree is computed.

For fixed $f$ and $F$, the only term of~\eqref{eq:psi2} that depends on $T$ and on its representatives is $-\sum_{\{f',e'\}\in E(T)}\bar z_{v_{f'e'}}$.
For a fixed tree, the representatives of different edges are chosen independently, so the best representative of an edge $\{f',e'\}$ is a vertex of $f'\cap e'$ with minimum value.
We therefore give every edge $\{f',e'\}$ of $I_H(F)$ the weight
\[
w(f',e'):=\min_{v\in f'\cap e'}\bar z_v.
\]

\begin{proposition}\label{prop:mst}
Let $f\in E$ and $F\subseteq E\setminus\{f\}$ be such that $I_H(F)$ is connected and $|C_f|\ge 2$.
Let $T^*$ be a minimum-weight spanning tree of $I_H(F)$ with respect to $w$, where the representative of every edge $\{f',e'\}$ is a vertex of $f'\cap e'$ with minimum value.
Then $T^*$ maximizes $\psi(f,F,T;\bar z)$ over all spanning trees $T$ of $I_H(F)$ and all choices of their representatives, and
\begin{equation}\label{eq:psiopt}
\psi(f,F,T^*;\bar z)=\sum_{e\in F}\bar z_e-\sum_{\{f',e'\}\in E(T^*)}w(f',e')-\bar z_f+\sum_{v\in U_f}(\bar z_v-1).
\end{equation}
\end{proposition}

\begin{proof}
For every spanning tree $T$ of $I_H(F)$ and every choice of its representatives,
\[
\sum_{\{f',e'\}\in E(T)}\bar z_{v_{f'e'}}\ \ge\ \sum_{\{f',e'\}\in E(T)}w(f',e')\ \ge\ \sum_{\{f',e'\}\in E(T^*)}w(f',e'),
\]
where the first inequality holds because $v_{f'e'}\in f'\cap e'$, and the second one because $T^*$ has minimum weight.
The other terms of~\eqref{eq:psi2} do not depend on $T$.
\end{proof}

The graph $I_H(F)$ has $|F|$ nodes and at most $\binom{|F|}{2}$ edges, so $T^*$ can be computed in $O(|F|^2\log|F|)$ time with Kruskal's algorithm~\cite[Section~4.5]{KleinbergTardos}.
Moreover, $I_H(F)$ and its weights depend only on $F$, so the same tree $T^*$ can be used for every hyperedge $f\in E\setminus F$.

For each $f\in E$ there are $2^{|E|-1}-1$ nonempty families $F\subseteq E\setminus\{f\}$, so the number of pairs $(f,F)$ is $|E|\,(2^{|E|-1}-1)$, which is exponential in $|E|$, and so may be the number of those that satisfy the assumptions of Definition~\ref{def:spanning-tree-inequality}.
We do not know whether the separation problem for the whole family can be solved in polynomial time.
The situation changes if the size of $F$ is bounded.
For an integer $k\ge 1$, we consider the spanning-tree inequalities with $|F|\le k$; these are the families separated in our experiments (Section~\ref{sec:exp-setup}), with $k\in\{2,3\}$.

\begin{proposition}\label{prop:sep-poly}
Let $k\ge 1$ and let $r:=\max_{e\in E}|e|$.
Given $\bar z\in\mathbb{R}^{V\cup E}$, one can find, in $O\bigl(|E|^{k}\,(k^2\log k+k\,r\,|E|)\bigr)$ time, a spanning-tree inequality with $|F|\le k$ that maximizes $\psi(f,F,T;\bar z)$, or conclude that no such inequality exists.
In particular, for every fixed $k$, the separation problem for spanning-tree inequalities with $|F|\le k$ can be solved in $O(r\,|E|^{k+1})$ time.
\end{proposition}

\begin{proof}
We enumerate all nonempty $F\subseteq E$ with $|F|\le k$; there are $\sum_{j=1}^{k}\binom{|E|}{j}\le 2\,|E|^k$ of them.
Fix one such $F$.
For each of the at most $\binom{k}{2}$ pairs $f',e'\in F$, we compute $f'\cap e'$ and, if it is nonempty, the weight $w(f',e')$, in $O(r)$ time by marking the vertices of $f'$ in an array indexed by $V$ and scanning $e'$.
This builds $I_H(F)$ and its weights in $O(k^2r)$ time.
If $I_H(F)$ is not connected, no spanning-tree inequality has this $F$, and we discard it.
Otherwise we compute a minimum-weight spanning tree $T^*$ in $O(k^2\log k)$ time, together with $\sum_{\{f',e'\}\in E(T^*)}w(f',e')$ and $\sum_{e\in F}\bar z_e$.
We then mark the vertices of $\bigcup_{e\in F}e$, in $O(kr)$ time, and scan every $f\in E\setminus F$: in $O(r)$ time we obtain $C_f$ and $U_f$ and check whether $|C_f|\ge 2$, and if so we evaluate~\eqref{eq:psiopt} in $O(r)$ time.
Since $k\le|E|$, each $F$ costs $O(k^2\log k+k\,r\,|E|)$, which gives the stated bound.

By Proposition~\ref{prop:mst}, for each pair $(f,F)$ that satisfies the assumptions of Definition~\ref{def:spanning-tree-inequality}, the computed value is the maximum of $\psi(f,F,T;\bar z)$ over all spanning trees $T$ of $I_H(F)$ and all choices of their representatives.
Every spanning-tree inequality with $|F|\le k$ arises from one of the enumerated pairs, so the best value found is the maximum violation over the whole family, and a violated inequality exists if and only if this value is positive.
\end{proof}

\subsection{Reducing the search}\label{subsec:separation-outer}

The algorithm in the proof of Proposition~\ref{prop:sep-poly} examines every family $F$ with $|F|\le k$.
Our implementation (Section~\ref{sec:exp-setup}) uses instead the following rules, which discard most pairs $(f,F)$ before any spanning tree is computed and, for $|F|\le 3$, still find a violated inequality whenever one exists (Proposition~\ref{prop:reduced-search}).

The first rule says that only hyperedges with a large value can belong to $F$.

\begin{lemma}\label{lem:root}
Let $(f,F,T)$ satisfy the assumptions of Definition~\ref{def:spanning-tree-inequality}.
Then $\psi(f,F,T;\bar z)\le\min_{e\in F}\bar z_e-\bar z_f$.
In particular, if $\psi(f,F,T;\bar z)>0$, then $\bar z_e>\bar z_f$ for every $e\in F$.
\end{lemma}

\begin{proof}
The last sum in~\eqref{eq:psi2} is nonpositive by~\eqref{ineq:alpha}.
Fix $e^*\in F$ and root $T$ at $e^*$.
Every $e\in F\setminus\{e^*\}$ is joined to its parent $p(e)$ by exactly one edge of $T$, and every edge of $T$ arises in this way from exactly one $e$.
Hence
\[
\sum_{e\in F}\bar z_e-\sum_{\{f',e'\}\in E(T)}\bar z_{v_{f'e'}}=\bar z_{e^*}+\sum_{e\in F\setminus\{e^*\}}\bigl(\bar z_e-\bar z_{v_{e\,p(e)}}\bigr)\le\bar z_{e^*},
\]
because $v_{e\,p(e)}\in e$ and therefore $\bar z_e\le\bar z_{v_{e\,p(e)}}$ by~\eqref{ineq:delta}.
So $\psi(f,F,T;\bar z)\le\bar z_{e^*}-\bar z_f$, and since $e^*\in F$ is arbitrary, the claim follows.
\end{proof}

Consequently, for a fixed $f$ it suffices to build $F$ from the hyperedges $e$ with $\bar z_e>\bar z_f$, and every $f$ with $\bar z_f=1$ can be skipped.

The second rule is that we only consider pairs with $|C_f|\ge 2$, which amounts to counting the vertices of $f$ covered by $F$.
This loses no violated inequality even outside Definition~\ref{def:spanning-tree-inequality}: if $|C_f|=1$, the inequality is implied by the standard linearization, as observed after the proof of Theorem~\ref{thm:tree}, and it is never violated by $\bar z$.

The third rule concerns the leaves of $T$.
By the proof of Corollary~\ref{cor:facet-necessary}, if a leaf $\ell$ of $T$ has no private vertex, then $(f,F,T)$ is a \deltatype-extension of $(f,F\setminus\{\ell\},T-\ell)$, and by Proposition~\ref{prop:delta_extension_dominance} the latter is violated at least as much.
Hence we may restrict the search to trees whose leaves all have a private vertex.
Our implementation uses the weaker condition that every leaf intersects $f$, so that hyperedges disjoint from $f$ are only needed as internal nodes of $T$.
The stronger condition gives the same bounds and a slightly faster separation: in the loop for the inequalities with $|F|\le 2$ %ST$_2$ 
on the $50$ instances of the main test set (Section~\ref{sec:exp-testset}), it reduces the number of candidate trees with $|F|=2$ examined by $21\%$ on average and the separation time by $14\%$ in geometric mean, and the loop becomes $7\%$ faster.
%It does not help for ST$_3$
It does not help for $|F|\le 3$, since we look %, which looks 
for inequalities with $|F|=3$ only when no inequality with $|F|\le 2$ is violated (Section~\ref{sec:exp-setup}): by Proposition~\ref{prop:delta_extension_dominance}, at that point no inequality with $|F|=3$ and a leaf without private vertex is violated, so the stronger condition only discards candidates that would be rejected anyway.
%\SDnew{The stronger condition gives the same bounds and, on the main test set (Section~\ref{sec:exp-testset}), it makes the cutting-plane loop for $|F|\le 2$ only $7\%$ faster.
%It does not help with $|F|=3$: we look for these inequalities only when none with $|F|\le 2$ is violated (Section~\ref{sec:exp-setup}), and then, by Proposition~\ref{prop:delta_extension_dominance}, none of them with a leaf without private vertex is violated.}

The rules above restrict which hyperedges may belong to $F$, but for a fixed $f$ many candidate leaves may remain.
For $|F|\le 3$, only the few with the largest value need to be considered.
Recall that the trace of a hyperedge $e$ on $f$ is $e\cap f$ (Section~\ref{sec:dominance}).
Since $C_f$ is the union of the traces of the hyperedges of $F$ and $U_f=f\setminus C_f$, the sets $C_f$ and $U_f$ depend on $F$ only through these traces.
This allows us to exchange a leaf of $T$ with a hyperedge that has the same trace and a larger value.

\begin{lemma}\label{lem:exchange}
Let $(f,F,T)$ satisfy the assumptions of Definition~\ref{def:spanning-tree-inequality} with $|F|\ge 2$.
Let $\ell$ be a leaf of $T$, let $p$ be its neighbor in $T$, and let $b:=v_{\ell p}$.
Let $\ell'\in E\setminus(F\cup\{f\})$ be such that $b\in\ell'$, $\ell'\cap f=\ell\cap f$ and $\bar z_{\ell'}\ge\bar z_\ell$.
Let $F':=(F\setminus\{\ell\})\cup\{\ell'\}$, and let $T'$ be obtained from $T$ by replacing $\ell$ with $\ell'$, the edge $\{\ell',p\}$ having representative $b$.
Then $(f,F',T')$ satisfies the assumptions of Definition~\ref{def:spanning-tree-inequality}, and
\[
\psi(f,F',T';\bar z)=\psi(f,F,T;\bar z)+\bar z_{\ell'}-\bar z_\ell\ \ge\ \psi(f,F,T;\bar z).
\]
\end{lemma}

\begin{proof}
Since $b\in\ell'\cap p$, the pair $\{\ell',p\}$ is an edge of the intersection graph of $F'$.
The other edges of $T$ do not involve $\ell$ and are unchanged, so $T'$ is a spanning tree of this intersection graph.
Since $\ell'$ and $\ell$ have the same trace on $f$, the sets $C_f$ and $U_f$ are the same for $F$ and $F'$, so $|C_f|\ge 2$ still holds.
Finally, in~\eqref{eq:psi2} the only term that changes is $\bar z_\ell$, which becomes $\bar z_{\ell'}$.
\end{proof}

For a fixed $f$, let
\[
N_f:=\{e\in E\setminus\{f\}:\ e\cap f\neq\emptyset,\ \bar z_e>\bar z_f\},
\qquad
M_f:=\{e\in E\setminus\{f\}:\ \bar z_e>\bar z_f\}.
\]
For a vertex $b$, a set $S\subseteq f$ and an integer $t\ge 1$, let $L_f(b,S,t)$ consist of the $t$ hyperedges with the largest value $\bar z_e$ (ties broken arbitrarily) among those $e\in N_f$ with $b\in e$ and $e\cap f=S$; if there are fewer than $t$ such hyperedges, $L_f(b,S,t)$ contains all of them.

\begin{proposition}\label{prop:reduced-search}
Let $k\in\{2,3\}$.
If some spanning-tree inequality with $|F|\le k$ is violated by $\bar z$, then there is a violated one, $(f,F,T)$ with $|F|\le k$, such that
\begin{itemize}
\item if $|F|=1$, say $F=\{\ell\}$, then $\ell\in N_f$ and $\bar z_\ell\ge\bar z_e$ for every $e\in N_f$ with $e\cap f=\ell\cap f$;
\item if $|F|=2$, say $F=\{\ell_1,\ell_2\}$ with representative $b$, then $\ell_i\in L_f(b,\ell_i\cap f,2)$ for $i=1,2$;
\item if $|F|=3$, then $T$ is a path $\ell_1,m,\ell_2$ with representatives $b\in\ell_1\cap m$ and $c\in\ell_2\cap m$, $m\in M_f$, $\ell_1\in L_f(b,\ell_1\cap f,3)$ and $\ell_2\in L_f(c,\ell_2\cap f,3)$.
\end{itemize}
\end{proposition}

\begin{proof}
Take a violated inequality $(f,F,T)$ with $|F|\le k$ and, among these, one with $|F|$ minimum.
If $|F|=1$, say $F=\{\ell\}$, then $|\ell\cap f|=|C_f|\ge 2$ and, by Lemma~\ref{lem:root}, $\bar z_\ell>\bar z_f$, so $\ell\in N_f$; replacing $\ell$ with a hyperedge of largest value among those $e\in N_f$ with $e\cap f=\ell\cap f$ changes neither $C_f$ nor $U_f$ and does not decrease the violation.
Otherwise, by the third rule above and the minimality of $|F|$, every leaf of $T$ intersects $f$, and by Lemma~\ref{lem:root} every $e\in F$ satisfies $\bar z_e>\bar z_f$.
Hence every leaf of $T$ belongs to $N_f$, and, if $|F|=3$, the middle node $m$ belongs to $M_f$.

Let $\ell$ be a leaf of $T$, attached through the representative $b$, and let $S:=\ell\cap f$.
Suppose that $\ell\notin L_f(b,S,|F|)$.
Then $L_f(b,S,|F|)$ contains $|F|$ hyperedges, each with value at least $\bar z_\ell$.
At most $|F|-1$ of them belong to $F\setminus\{\ell\}$, so at least one of them, say $\ell'$, does not belong to $F$; moreover $\ell'\neq f$.
By Lemma~\ref{lem:exchange}, replacing $\ell$ with $\ell'$ gives a spanning-tree inequality with the same $|F|$ that is violated at least as much.
Applying this to each of the two leaves gives the claim.
\end{proof}

For $|F|=3$, the middle node can be discarded with a stronger test than the one of Lemma~\ref{lem:root}, which also takes into account the cost of attaching the two leaves.

\begin{lemma}\label{lem:attach}
Let $f\in E$ and $m\in M_f$, and let
\[
\lambda_f(m):=\min_{b\in m}\Bigl(\bar z_b-\max\{\bar z_e:\ e\in N_f,\ b\in e\}\Bigr),
\]
where the maximum over the empty set is $-\infty$.
Then $\lambda_f(m)\ge 0$, and every $(f,F,T)$ as in Proposition~\ref{prop:reduced-search} with $|F|=3$ and middle node $m$ satisfies
\[
\psi(f,F,T;\bar z)\le\bar z_m-\bar z_f-2\lambda_f(m).
\]
\end{lemma}

\begin{proof}
By~\eqref{ineq:delta}, $\bar z_e\le\bar z_b$ whenever $b\in e$, hence $\lambda_f(m)\ge 0$.
Rooting $T$ at $m$ as in the proof of Lemma~\ref{lem:root} gives
\[
\psi(f,F,T;\bar z)\le\bar z_m-\bar z_f-(\bar z_b-\bar z_{\ell_1})-(\bar z_c-\bar z_{\ell_2}).
\]
Since $\ell_1\in N_f$ and $b\in\ell_1\cap m$, we have $\bar z_b-\bar z_{\ell_1}\ge\lambda_f(m)$, and in the same way $\bar z_c-\bar z_{\ell_2}\ge\lambda_f(m)$.
\end{proof}

Hence only the middle nodes $m\in M_f$ with $\bar z_m-\bar z_f>2\lambda_f(m)$ need to be examined.
Computing $\lambda_f(m)$ requires, for each vertex $b$, only the largest value of a hyperedge of $N_f$ containing $b$, that is, the best first element of the lists $L_f(b,S,3)$ over all traces $S$.

Consequently, the separation over $|F|\le 3$ only needs, for each $f$, the lists $L_f(b,S,2)$ and $L_f(b,S,3)$ for all vertices $b$ and all traces $S\subseteq f$, of which there are at most $2^{|f|}$.
For $|F|=2$ it combines two lists attached to the same vertex $b$; for $|F|=3$ it enumerates the middle nodes $m\in M_f$ that pass the test of Lemma~\ref{lem:attach} and the vertices $b,c\in m$, and combines two lists.
In both cases it keeps only the combinations with $|C_f|\ge 2$, and the vertex $b$ (respectively $c$) gives the representative of the corresponding tree edge.
All these rules discard only pairs $(f,F)$, or trees $T$, that cannot yield a violated inequality, or that are dominated by another candidate that is still examined.
Hence the separation remains exact: whenever the family contains an inequality violated by $\bar z$, a violated inequality is found.

%%%%%%%%%%%%%%%%%%%%%%%%%%%%%%%%%%%%%%%%%%%%%%%%%%%%%%%%%%%%%%%%%%%%%%
%%%%%%%%%%%%%%%%%%%%%%%%%%%%%%%%%%%%%%%%%%%%%%%%%%%%%%%%%%%%%%%%%%%%%%

\section{Computational experiments}\label{sec:computationalexperiments}

In this section we evaluate spanning-tree inequalities computationally, on two questions.
The first one is polyhedral: how much of the integrality gap of the standard linearization they close, compared with flower inequalities~\cite{DelPiaKhajavirad2018} (Definition~\ref{def:flower-inequality}) and running-intersection inequalities~\cite{DelPiaKhajavirad2021}.
As in~\cite{DelPiaDiGregorio2021}, we measure it by the percentage of the integrality gap closed at the root node.
The second one is practical: whether adding spanning-tree inequalities to a mixed-integer programming solver reduces its solving time.
Here we follow~\cite{DelPiaKhajaviradSahinidis2020}, where running-intersection inequalities were added to the global solver BARON and its running times were compared with and without the new cuts; in our case the solver is Gurobi~\cite{Gurobi}.
On random instances built as in~\cite{DelPiaDiGregorio2023},
spanning-tree inequalities close on average more than $80\%$ of the
integrality gap, considerably more than flower and
running-intersection inequalities, on dense and on sparse hypergraphs.
On the dense ones, most of the improvement over
running-intersection inequalities comes from the odd $\beta$-cycle
inequalities with a single negative hyperedge, which are spanning-tree
inequalities (Proposition~\ref{prop:odd-beta-spanning-tree}).
With the spanning-tree inequalities with $|F|\le 2$ as user cuts,
Gurobi is about three times faster and solves all instances within the
time limit.
Larger families $F$ strengthen the bound only slightly, at a much
higher separation cost, so $|F|\le 2$ is the best compromise among the
families that we tested.
On the instances of the low autocorrelation binary sequence problem, instead, all these families give the same bound, which is already attained by the inequalities common to all of them.
The code, the instance generator and all the results are publicly available at \url{https://github.com/dettorig/BinPolyOpt}.

\subsection{Experimental setup}\label{sec:exp-setup}

Each instance is given by a hypergraph $G=(V,E)$, with $n:=|V|$, $m:=|E|$ and $2\le|e|\le 6$ for all $e\in E$, and by integer coefficients $c_v$, $v\in V$, and $c_e$, $e\in E$.
The problem is to minimize $\sum_{v\in V}c_vz_v+\sum_{e\in E}c_ez_e$ over $P_G$.

\paragraph{Relaxations}
We compare the standard linearization (SL) with the relaxations obtained by adding to it the flower inequalities (FL), the running-intersection inequalities (RI), as outlined in~\cite{DelPiaKhajaviradSahinidis2020}, the spanning-tree inequalities with $|F|\le k$ (ST$_k$, $k=2,3$), and both running-intersection and spanning-tree inequalities with $|F|\le 3$ (RI+ST$_3$).
ST$_k$ contains, for every pair $(f,F)$ with $|F|\le k$ that satisfies the assumptions of Definition~\ref{def:spanning-tree-inequality}, the inequalities of all spanning trees of $I_H(F)$ and all choices of representatives.
For a relaxation R we denote by $\mathrm{opt}(\mathrm{R})$ the minimum of the objective over R.

\paragraph{Computing the bounds}
We compute each bound with a cutting-plane loop: starting from SL, in each round we solve the separation problem at the current optimal point, add at most the three most violated inequalities for each hyperedge $f$ (for FL and RI, for each center $e_0$) and at most $2000$ inequalities in total, and re-optimize with the dual simplex method. 
For ST$_3$, in each round we first separate the inequalities with $|F|\le 2$, and those with $|F|=3$ only if none of the former is violated; for RI+ST$_3$, we first separate RI, then ST$_2$, then ST$_3$.
An inequality counts as violated if its violation exceeds $10^{-5}$, and the loop stops only when no violated inequality exists.
Hence the caps affect only the number of rounds, and each bound is the optimal value of the corresponding relaxation, up to the tolerance.

All separation algorithms are exact, that is, they find a violated inequality of the family whenever one exists.
For ST$_k$ we use Proposition~\ref{prop:mst}, combined with the rules of Section~\ref{subsec:separation-outer} to discard the pairs $(f,F)$ that cannot yield a violated inequality.
For RI we use the algorithm of~\cite[Section~4]{DelPiaKhajaviradSahinidis2020}.
For a center $e_0$ and each subset of $e_0$ with at least two vertices, the only candidate neighbor is the hyperedge with the largest LP value among those that meet $e_0$ exactly in that subset~\cite[Proposition~1]{DelPiaKhajaviradSahinidis2020}, and a running-intersection inequality centered at $e_0$ has at most $|e_0|-1$ neighbors~\cite[Lemma~1]{DelPiaKhajaviradSahinidis2020}.
Since $|e_0|\le 6$, we enumerate all admissible sets of neighbors.
In contrast, \cite{DelPiaKhajaviradSahinidis2020} allow at most $\min\{r,4\}$ neighbors, where $r$ is the rank of the hypergraph: this is no restriction on their instances ($r\le 4$), but it would be one on ours ($r=6$).
FL is separated by the same enumeration, restricted to sets of neighbors whose intersections with $e_0$ are pairwise disjoint.
This is polynomial because the rank is bounded, whereas on general hypergraphs separating flower inequalities is NP-hard~\cite[Section~3]{DelPiaKhajaviradSahinidis2020}.
The bounds depend only on the families, not on how the inequalities are separated; the times, instead, depend also on the separation procedures.

\paragraph{Measures}
As in~\cite{DelPiaDiGregorio2021}, we measure the strength of a relaxation R by the percentage of the integrality gap of SL that it closes~\cite{FischettiLodi2007}:
\[
\mathrm{gap}(\mathrm{R}):=100\cdot\frac{\mathrm{opt}(\mathrm{R})-\mathrm{opt}(\mathrm{SL})}{\mathrm{opt}(P_G)-\mathrm{opt}(\mathrm{SL})}.
\]
We average percentages arithmetically and times geometrically.

\paragraph{Solving with Gurobi}
To measure the effect on a mixed-integer programming solver, we solve each instance with Gurobi in two ways: alone, on the formulation given by SL with $z_v\in\{0,1\}$ for all $v\in V$; and after running the loop for R $\in\{\mathrm{ST}_2,\mathrm{ST}_3,\mathrm{RI}\}$, passing to Gurobi as user cuts the inequalities of R that have a nonzero dual multiplier in the final linear program of the loop.
User cuts are a built-in option of Gurobi: the solver adds such an inequality to its relaxations when it is violated.
The time of the second run includes the loop.
Each run has a time limit of $3600$ seconds, and unsolved instances are counted with $3600$ seconds.
As in~\cite[Table~1]{DelPiaKhajaviradSahinidis2020}, we also compare the times with and without cuts instance by instance.

\paragraph{Environment}
All experiments were run on a laptop with an AMD Ryzen~5 processor (6 cores) and 8\,GB of RAM, under Windows~11.
Our code is written in Python~3.11, and linear and mixed-integer programs are solved with Gurobi~13.0.3~\cite{Gurobi}, using five threads and random seed $0$.
All coefficients are integers, hence so is the objective value; we therefore set the absolute optimality tolerance of Gurobi to $0.999$ and the relative one to $0$, which still proves optimality.
All other parameters keep their default values.
Times are wall-clock times in seconds.

\subsection{Test sets}\label{sec:exp-testset}

\paragraph{Random instances}
We generate random hypergraphs as in~\cite[Section~4]{DelPiaDiGregorio2023}, which follows the setting of~\cite{CramaRodriguezHeck2017}.
Given $n$ and $m$, each hyperedge is generated independently: its cardinality $c$ is drawn with probability proportional to $2^{1-c}$, so that small hyperedges are more frequent, and its $c$ vertices are drawn uniformly from $V$ without repetition; a hyperedge identical to one already generated is discarded and drawn again.
In~\cite{DelPiaDiGregorio2023} the cardinality ranges over $\{2,\dots,n\}$; we restrict it to $\{2,\dots,6\}$, which excludes only about $3\%$ of the hyperedges.\footnote{Since repeated hyperedges are discarded, on our dense instances the pairs of vertices run out first (for $n=40$ there are only $\binom{40}{2}=780$ of them): hyperedges of cardinality two are between $35\%$ and $47\%$ of all hyperedges, instead of the nominal $52\%$.}
The instances of~\cite{DelPiaDiGregorio2023} have no objective function: we draw every coefficient $c_v$ and $c_e$ uniformly from $\{-100,\dots,100\}\setminus\{0\}$.

Our main test set consists of $50$ instances: $n=40$ with $m\in\{1250,1500,1750\}$ and $n=60$ with $m\in\{1250,1500\}$, ten instances for each pair $(n,m)$.
We chose these sizes after a pilot run, so that Gurobi alone needs between about one minute and one hour: on sparser instances it is too fast for the effect of the cuts to be measured.
Gurobi alone solves $47$ instances within the time limit; the remaining three are solved in the runs with cuts, so the optimal value $\mathrm{opt}(P_G)$ is known for all $50$ instances.

These instances are dense, with $m/n$ between about $21$ and $44$.
In order to check that spanning-tree inequalities are also effective on sparser hypergraphs, we generated a second test set with the same generator and the same coefficients: $n\in\{20,30,40,50,60\}$, $m=qn$ with $q\in\{2,4,8,16\}$, and five instances for each pair $(n,q)$, $100$ instances in total.
These instances are too easy for a meaningful comparison of solving times: Gurobi alone solves each of them in $0.07$ seconds in median and in at most $72$ seconds.
We therefore report only the integrality gap, for which they are informative.
The optimal value $\mathrm{opt}(P_G)$ is computed by Gurobi and proven for all instances.
On $11$ instances SL is already optimal, so the gap closed is undefined: $10$ of them have $m=2n$ and one has $n=20$, $m=80$.
We exclude them, which leaves $89$ instances.
On this test set Gurobi uses six threads, and we also report ST$_4$, and RI+ST$_4$ in place of RI+ST$_3$.

\paragraph{Bernasconi instances}
Finally, we consider the instances of the low autocorrelation binary sequence problem~\cite{Bernasconi1987} available in~\cite{POLIP,MINLPLib}.
Instance bern$n$.$r$ has $n$ variables and interaction range~$r$~\cite{LiersMarinariPagaczEtal2010}: every monomial of the objective involves variables whose indices differ by less than~$r$.
The objective has degree at most four, so $2\le|e|\le 4$ for all $e\in E$.
We consider the $33$ instances with at most $15{,}000$ hyperedges; the remaining $11$ have between $15{,}344$ and $52{,}515$ hyperedges, while the loop for RI already takes $9{,}571$ seconds on bern40.30, which has $12{,}650$.
As in~\cite{DelPiaDiGregorio2021}, we use as $\mathrm{opt}(P_G)$ the best known objective value reported in~\cite{POLIP,MINLPLib}.
It is proven optimal for $15$ of the $33$ instances; for the others, the percentage of the gap closed that we report is a lower bound on the true one.
On these instances Gurobi uses six threads, and we only compute the bounds.

\subsection{Integrality gap}\label{sec:exp-gap}

Table~\ref{tab:gap} reports, for the main test set, the average percentage of the integrality gap of SL closed by each relaxation, the geometric mean of the time of the cutting-plane loop, and the average number of rounds and of inequalities added in the loop.

\begin{table}[htbp]
\centering
\caption{Main test set: average percentage of the integrality gap of SL closed by each relaxation (ten instances per row), and, over all $50$ instances, geometric mean of the time of the cutting-plane loop and average number of rounds and of inequalities added over all rounds.}
\label{tab:gap}
% source: rand_results/gap_large/*.json (runs.<R>.gap_closed, loop_time, rounds; cuts_generated for FL, RI+ST3)
%         rand_results/solve/*.json (runs.<R>.loop.cuts_generated for ST2, RI, ST3);
%         for ST2, RI, ST3 the gap_large entries are copies of the solve loops (same rounds, bound and loop time)
\begin{tabular}{rr rrrrr}
\toprule
$n$ & $m$ & ST$_2$ & ST$_3$ & FL & RI & RI+ST$_3$\\
\midrule
40 & 1250 & 83.6 & 84.7 & 54.7 & 75.8 & 84.7\\
40 & 1500 & 81.9 & 82.4 & 55.6 & 75.0 & 82.4\\
40 & 1750 & 81.3 & 81.6 & 55.9 & 75.0 & 81.6\\
60 & 1250 & 81.4 & 83.7 & 40.3 & 61.0 & 83.7\\
60 & 1500 & 78.6 & 80.3 & 39.1 & 61.4 & 80.3\\
\midrule
\multicolumn{2}{l}{All} & 81.4 & 82.6 & 49.1 & 69.6 & 82.6\\
\midrule
\multicolumn{2}{l}{Loop time (s)} & 13.6 & 66.6 & 0.8 & 6.3 & 67.3\\
\multicolumn{2}{l}{Rounds} & 10.5 & 22.1 & 6.4 & 10.3 & 40.2\\
\multicolumn{2}{l}{Cuts added} & 9{,}074 & 9{,}647 & 1{,}941 & 6{,}127 & 9{,}494\\
\bottomrule
\end{tabular}
\end{table}

\begin{figure}[htbp]
\centering
\includegraphics[width=0.5\textwidth]{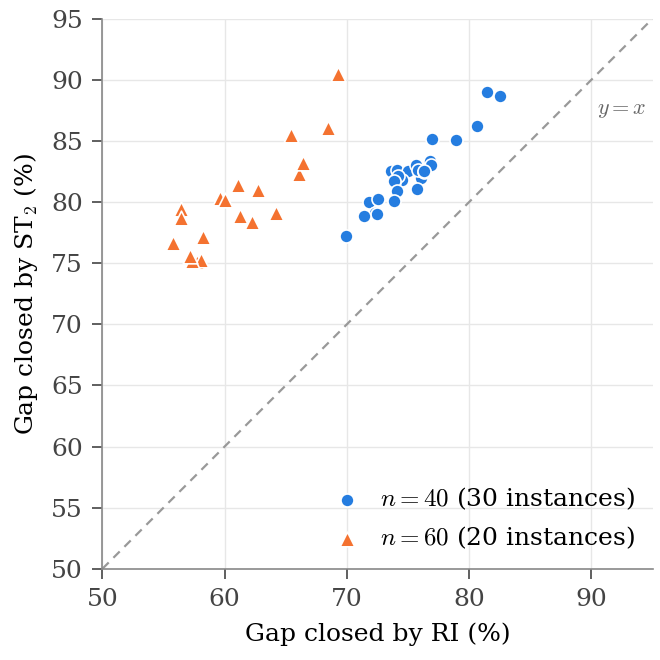}
\caption{Main test set: percentage of the integrality gap of SL closed by RI (horizontal axis) and by ST$_2$ (vertical axis) on each instance. All points lie above the diagonal $y=x$.}
\label{fig:gap-scatter}
\end{figure}

Spanning-tree inequalities close most of the gap: on average $81.4\%$ with ST$_2$ and $82.6\%$ with ST$_3$, against $69.6\%$ for RI and $49.1\%$ for FL.
Moreover, ST$_2$ gives a better bound than RI on every instance (Figure~\ref{fig:gap-scatter}), closing between $5.3$ and $23.0$ percentage points more of the gap.
The difference grows with the number of vertices: it is between $5.3$ and $8.9$ points for $n=40$ and between $14.9$ and $23.0$ points for $n=60$, since spanning-tree inequalities close about the same percentage for $n=40$ and $n=60$, while running-intersection and flower inequalities lose about $14$ and $16$ points, respectively.

Running-intersection inequalities add almost nothing to spanning-tree inequalities: the columns ST$_3$ and RI+ST$_3$ of Table~\ref{tab:gap} coincide after rounding.
This is not because running-intersection inequalities are implied by spanning-tree inequalities, which is false in general (Proposition~\ref{prop:non-containment}).
At the final LP point of the loop for ST$_3$, violated running-intersection inequalities exist in $29$ of the $50$ instances.
On the other $21$, this point satisfies all running-intersection inequalities, so RI+ST$_3$ and ST$_3$ necessarily give the same bound; on the $29$, RI+ST$_3$ gives a better bound in every case.
The improvement, however, is only $0.008$ percentage points on average over the $50$ instances and at most $0.103$.
Conversely, since ST$_2$ gives a better bound than RI on every instance, at the optimum of RI some spanning-tree inequality is always violated.

Larger families $F$ help only slightly.
ST$_3$ improves ST$_2$ on every instance, but only by $1.2$ points on average and at most $3.2$, while its loop is about five times slower.
We also ran the loop for ST$_4$ on one instance for each pair $(n,m)$: it improves the bound of ST$_3$ by at most $0.14$ percentage points, while its loop takes between $123$ and $956$ seconds, up to $13$ times as long as the loop for ST$_3$.
The loop of ST$_3$ is slower not because it adds more inequalities: on average it adds $9{,}647$, against $9{,}074$ for ST$_2$ (Table~\ref{tab:gap}).
It needs, however, about twice as many rounds, $22.1$ against $10.5$, because it looks for violated inequalities with $|F|=3$ only when none with $|F|\le 2$ is violated, and its separation takes $2.5$ seconds per round in geometric mean, against $0.55$ for ST$_2$.
Almost all the active inequalities of ST$_2$ belong to the known families.
In the final LP of the loop for ST$_2$, $56{,}657$ spanning-tree inequalities have a nonzero dual multiplier over the $50$ instances.
Of these, $14{,}434$ have $|F|=1$, and are therefore flower and running-intersection inequalities.
Of the $42{,}223$ with $|F|=2$, $30{,}427$ are odd $\beta$-cycle inequalities (Proposition~\ref{prop:odd-beta-spanning-tree}), $11{,}704$ are running-intersection inequalities (Proposition~\ref{prop:running-intersection-spanning-tree}), and only $92$ belong to neither family.
Hence the active inequalities of ST$_2$ that are not running-intersection inequalities are mainly odd $\beta$-cycle inequalities with a single negative hyperedge.
Inequalities outside these families appear in significant number for $|F|=3$: in the final LP of the loop for ST$_3$, $5{,}154$ of the $9{,}387$ active inequalities with $|F|=3$ are neither running-intersection nor odd $\beta$-cycle inequalities; in each of them, some representative does not belong to $f$ and some vertex belongs to three hyperedges of $F\cup\{f\}$.
To measure how much the odd $\beta$-cycle inequalities
contribute to the bound, we also computed the bound of the relaxation
obtained by adding to SL the running-intersection inequalities and
only the odd $\beta$-cycle inequalities with $|E^-|=1$ associated with
$\beta$-cycles of length three, that is, the spanning-tree
inequalities with $|F|=2$ of
Proposition~\ref{prop:odd-beta-spanning-tree}, which we separate
exactly.
It closes on average $81.7\%$ of the gap, and on every instance
between $0.03$ and $0.98$ percentage points more than ST$_2$.
Hence, on these instances, these odd $\beta$-cycle inequalities are
enough to explain the advantage of ST$_2$ over RI.
RI+ST$_3$ gives a better bound than this relaxation on every instance,
by $0.9$ points on average.
This improvement comes from the other spanning-tree inequalities with
$|F|\le 3$, which include the odd $\beta$-cycle inequalities with
$|E^-|=1$ associated with $\beta$-cycles of length four.

The same ranking holds on the sparser test set, as Table~\ref{tab:small} shows.
Spanning-tree inequalities close on average $91.8\%$ of the gap with ST$_2$ and $94.0\%$ with ST$_3$, against $68.1\%$ for RI and $54.8\%$ for FL, and ST$_2$ is never weaker than RI.
This also holds on the sparsest instances ($q=2$), where ST$_2$ closes $90.4\%$ against $75.1\%$ for RI and $73.4\%$ for FL.
There, however, ST$_2$ and RI give the same bound on $11$ of the $15$ instances, and most of the difference between the two averages comes from two instances on which RI closes none of the gap while ST$_2$ closes all of it.
Finally, ST$_4$ improves ST$_3$ by only $0.2$ points on average, and RI+ST$_4$ differs from ST$_4$ by at most $0.04$ points.

\begin{table}[htbp]
\centering
\caption{Sparser random instances: average percentage of the integrality gap of SL closed, for each density $q=m/n$, over the instances where SL is not optimal.}
\label{tab:small}
% source: rand_results/gap/results.csv (<R>_gap_closed)
\begin{tabular}{rr rrrrrr}
\toprule
$q$ & inst. & ST$_2$ & ST$_3$ & ST$_4$ & FL & RI & RI+ST$_4$\\
\midrule
 2 & 15 & 90.4 & 93.2 & 93.2 & 73.4 & 75.1 & 93.2\\
 4 & 24 & 97.0 & 98.7 & 98.8 & 55.1 & 64.6 & 98.8\\
 8 & 25 & 91.8 & 94.6 & 95.1 & 48.9 & 64.4 & 95.1\\
16 & 25 & 87.5 & 89.4 & 89.6 & 49.3 & 70.9 & 89.6\\
\midrule
All & 89 & 91.8 & 94.0 & 94.2 & 54.8 & 68.1 & 94.2\\
\bottomrule
\end{tabular}
\end{table}

\subsection{Solving time}\label{sec:exp-time}

Table~\ref{tab:time} reports, for each pair $(n,m)$ of the main test set, the geometric mean of the time needed to solve the instances with Gurobi alone and with Gurobi after adding the inequalities of ST$_2$, RI and ST$_3$ as user cuts.

\begin{table}[htbp]
\centering
\caption{Geometric mean of the solving time in seconds (ten instances per row).
The times with cuts include the cutting-plane loop.
Unsolved: instances not solved by Gurobi alone within $3600$ seconds, counted with $3600$ seconds; with cuts, all instances are solved.
The last rows give, over all $50$ instances, the geometric mean of the time of the loop and of its separation part, of the time of Gurobi after the loop, and of the number of branch-and-bound nodes.
Geometric means are not additive, so the times of the loop and of Gurobi after the loop do not sum to the row All.}
\label{tab:time}
% source: rand_results/solve/*.json (runs.<s>.status, total_time)
\begin{tabular}{rr r rrrr}
\toprule
$n$ & $m$ & Unsolved & Gurobi & ST$_2$ & RI & ST$_3$\\
\midrule
40 & 1250 & 0 &  148 &  53 &  58 &  99\\
40 & 1500 & 0 &  488 & 148 & 190 & 189\\
40 & 1750 & 0 &  926 & 328 & 415 & 390\\
60 & 1250 & 0 &  340 & 100 & 142 & 158\\
60 & 1500 & 3 & 1794$^*$ & 557 & 712 & 586\\
\midrule
\multicolumn{2}{l}{All} & 3 & 527$^*$ & 170 & 215 & 232\\
\midrule
\multicolumn{3}{l}{Loop (s)} & -- & 13.6 & 6.3 & 66.6\\
\multicolumn{3}{l}{\quad of which separation (s)} & -- & 5.7 & 2.9 & 55.5\\
\multicolumn{3}{l}{Gurobi after the loop (s)} & 527$^*$ & 145 & 203 & 128\\
\multicolumn{3}{l}{Branch-and-bound nodes} & 15924$^*$ & 5040 & 6628 & 4460\\
\bottomrule
\multicolumn{7}{l}{\footnotesize $^*$Lower bound, since unsolved instances are stopped after $3600$ seconds.}
\end{tabular}
\end{table}

Spanning-tree inequalities make Gurobi about three times faster: with ST$_2$ the geometric mean decreases from $527$ to $170$ seconds, and the reduction is between $2.8$ and $3.4$ times for every pair $(n,m)$.
Gurobi with ST$_2$ is at least $1.98$ times faster than Gurobi alone on every instance, and at least two times faster on $49$ of the $50$ instances.
Moreover, the three instances that Gurobi alone does not solve within the time limit are solved in at most $1505$ seconds; on these instances Gurobi alone finds an optimal solution, but after $3600$ seconds its relative gap is still between $6.2\%$ and $6.4\%$.
Running-intersection inequalities also help, but less: the geometric mean decreases to $215$ seconds, and ST$_2$ is faster than RI on every pair $(n,m)$.

The stronger bound of ST$_3$ does not pay off.
Its cutting-plane loop takes $67$ seconds in geometric mean, against $14$ for ST$_2$, and $55$ of these seconds are spent in the separation (Table~\ref{tab:time}).
This cost is not recovered during the solve: ST$_3$ is slower than ST$_2$ on every pair $(n,m)$.
The cuts of ST$_3$ are not the problem: after the loop, Gurobi needs $128$ seconds with ST$_3$ against $145$ with ST$_2$, and it explores the fewest branch-and-bound nodes.
Given the results of ST$_4$ in Section~\ref{sec:exp-gap}, we did not use ST$_4$ with Gurobi.
Among the families we tested, ST$_2$ offers the best trade-off between the strength of the bound and the cost of the separation.

\subsection{Bernasconi instances}\label{sec:exp-bernasconi}

On bern20.3 and bern25.3, SL is already optimal: all their hyperedges have two vertices and form an acyclic graph, and therefore a Berge-acyclic hypergraph, for which SL coincides with $P_G$~\cite{BuchheimCramaRodriguezHeck2019}.
On the other $31$ instances, all the relaxations of Section~\ref{sec:exp-setup}, and also ST$_4$, close the same percentage of the gap, between $63.3\%$ and $66.7\%$; the results for each instance are available with our code.
The reason is that a subfamily common to all the families already attains the bound: the 2-link inequalities of~\cite{CramaRodriguezHeck2017}, that is, the spanning-tree inequalities with $F=\{e\}$, which are also the flower and running-intersection inequalities with a single neighbor (Section~\ref{sec:spanning-tree-inequalities}).
A cutting-plane loop that separates only these inequalities reaches the same bound on all $31$ instances.
The families therefore differ only in the cost of the separation, and FL has the fastest loop: $2.1$ seconds in geometric mean, against $7.1$ for ST$_2$ and $7.3$ for RI; the loops of ST$_3$ and ST$_4$ find no violated inequality with $|F|\ge 3$ and coincide with the loop of ST$_2$ up to a final check.

These bounds are not the limit of the known inequalities.
Del Pia and Walter~\cite{DelPiaWalter2024} report results on the same instances, with a different reference value, namely a primal bound computed by SCIP in one hour.
Flower inequalities with one neighbor close $63\%$ of the gap on bern20.15, bern25.25 and bern30.30, as in our experiments, and adding simple odd $\beta$-cycle inequalities, which can have Chv\'atal rank two, raises it to $74\%$; on bern20.5 and bern40.5 it rises from $65\%$ to $77\%$.
On these instances, therefore, the rank-one families that we compared stop at the same bound, while a family of rank two goes further.

%%%%%%%%%%%%%%%%%%%%%%%%%%%%%%%%%%%%%%%%%%%%%%%%%%%%%%%%%%%%%%%%%%%%%%
%%%%%%%%%%%%%%%%%%%%%%%%%%%%%%%%%%%%%%%%%%%%%%%%%%%%%%%%%%%%%%%%%%%%%%

\section{Conclusion}\label{sec:conclusion}

We introduced spanning-tree inequalities for the multilinear polytope.
Given a hyperedge $f$ and a family $F$ of hyperedges whose intersection graph is connected and that covers at least two vertices of $f$, the inequality is built from a spanning tree of this intersection graph.
We showed that these inequalities are Chv\'atal--Gomory cuts of rank exactly one for the standard linearization, and that they contain the odd $\beta$-cycle inequalities with a single negative hyperedge and a subclass of the running-intersection inequalities.
Neither spanning-tree nor running-intersection inequalities contain the other family, and some spanning-tree inequalities define facets that are not defined by flower, running-intersection or odd $\beta$-cycle inequalities.
We also identified two dominance relations, \deltatype-extensions and \epsilontype-extensions, which say which hyperedges are worth adding to $F$: they give necessary conditions for a spanning-tree inequality to be facet-defining, and rules to restrict the search in the separation problem.
For fixed $f$ and $F$, the separation reduces to a minimum spanning tree problem, and for every fixed bound on $|F|$ it can be solved in polynomial time.

On random instances, the spanning-tree inequalities with $|F|\le 3$ close on average $82.6\%$ of the integrality gap of the standard linearization, against $69.6\%$ for running-intersection and $49.1\%$ for flower inequalities, and, added as user cuts, those with $|F|\le 2$ make Gurobi about three times faster.
On the instances of the low autocorrelation binary sequence problem, instead, all the families that we tested give the same bound, which simple odd $\beta$-cycle inequalities of rank two improve~\cite{DelPiaWalter2024}.

Several questions remain open.
The first one concerns the facets of the multilinear polytope.
%
%\SD{Is there a facet-defining spanning-tree inequality with $|F|\ge 2$ ``generated'' by a Berge-cycle that is not a $\gamma$-cycle? In our enumeration on random hypergraphs with at most $7$ vertices, hyperedges of size $2$ to $4$ and $|F|\le 4$, we found none: the $1{,}033$ facet-defining inequalities with no $\gamma$-cycle through $f$ all have $|F|=1$, and none of the $275{,}885$ inequalities with $|F|\ge 2$ and no $\gamma$-cycle through $f$ is facet-defining. Report these numbers? If so, Giovanni should rerun the enumeration with his code, so that it is in the repository.}
The conditions of Corollary~\ref{cor:facet-necessary} and Proposition~\ref{prop:gamma-cycle} are only necessary, and a characterization of the facet-defining spanning-tree inequalities is not known.
%\GD{The conditions of Corollary~\ref{cor:facet-necessary} are only necessary, and a characterization of the facet-defining spanning-tree inequalities is not known.
%A natural candidate would be the inequalities for which the hyperedges of $F\cup\{f\}$ can be arranged in a $\gamma$-cycle through $f$, but facet-defining spanning-tree inequalities need not be of this kind.
%For instance, let $G$ have the hyperedges $f:=\{v_1,v_2,v_3,v_4\}$, $e_{13}:=\{v_1,v_3\}$, $e_{14}:=\{v_1,v_4\}$ and $e_{24}:=\{v_2,v_4\}$, and let $F:=\{e_{13},e_{14},e_{24}\}$: the spanning-tree inequality $z_{e_{13}}+z_{e_{14}}+z_{e_{24}}-z_{v_1}-z_{v_4}-z_f\le 0$ defines a facet of $P_G$, as one checks directly, but the only Berge-cycle with hyperedges $F\cup\{f\}$, namely $v_3,e_{13},v_1,e_{14},v_4,e_{24},v_2,f,v_3$, is not a $\gamma$-cycle, since $v_1$ and $v_4$ belong to three of its hyperedges.
%It contains, however, the $\gamma$-cycle $v_4,e_{14},v_1,f,v_2,e_{24},v_4$.
%We enumerated all the spanning-tree inequalities with $|F|\le 4$ of $420$ random hypergraphs with at most $7$ vertices, and, for every facet-defining one with $|F|\ge 2$, the partial hypergraph with hyperedges $F\cup\{f\}$ contains a $\gamma$-cycle through $f$; the code is available in our repository.
%This suggests the following question: if a spanning-tree inequality with $|F|\ge 2$ defines a facet of $P_G$, does the partial hypergraph with hyperedges $F\cup\{f\}$ contain a $\gamma$-cycle through $f$?}
The second question concerns the complexity of the separation problem for the whole family, whose number of candidate pairs $(f,F)$ is exponential.
It remains to understand whether it can be solved in polynomial time, or for which classes of hypergraphs; since in our experiments the cost of the separation is what limits the use of larger families, faster separation for $|F|\ge 3$ would also have a direct practical impact.
Finally, it remains to understand which structural properties of a hypergraph determine whether spanning-tree inequalities improve upon flower and running-intersection inequalities, as they do on random instances but not on the instances of the low autocorrelation binary sequence problem.

% -------------------------------------------------------------------
% Code and data availability (unnumbered, before the references)
% -------------------------------------------------------------------

%\section*{Code and data availability}
%
%The source code accompanying this work is publicly available at
%\url{https://github.com/dettorig/BinPolyOpt}. The repository contains the
%code used to generate and examine spanning--tree inequalities and to perform
%the computational experiments.

\section*{Acknowledgments}

This research benefited from the support of the FMJH Program PGMO (P-2024-0011).

\bibliographystyle{plain}
\bibliography{references}

@article{DelPiaDiGregorio2021,
  author  = {Del Pia, Alberto and Di Gregorio, Silvia},
  title   = {Chv{\'a}tal Rank in Binary Polynomial Optimization},
  journal = {INFORMS Journal on Optimization},
  volume  = {3},
  number  = {4},
  pages   = {315--349},
  year    = {2021},
  doi     = {10.1287/ijoo.2019.0049}
}

@article{Fortet1960,
  author    = {Fortet, Robert},
  title     = {Applications de l'algèbre de {B}oole en recherche opérationnelle},
  journal   = {Revue Française de Recherche Opérationnelle},
  volume    = {4},
  pages     = {17--26},
  year      = {1960}
}

@book{GareyJohnson1979,
  author    = {Garey, Michael R. and Johnson, David S.},
  title     = {Computers and Intractability: A Guide to the Theory of {NP}-Completeness},
  publisher = {W. H. Freeman and Company},
  year      = {1979},
  address   = {San Francisco},
  isbn      = {0-7167-1045-5}
}

@article{Padberg1989,
  author    = {Manfred W. Padberg},
  title     = {The Boolean Quadric Polytope: Some Characteristics, Facets and Relatives},
  journal   = {Mathematical Programming},
  volume    = {45},
  number    = {1--3},
  pages     = {139--172},
  year      = {1989},
  doi       = {10.1007/BF01589101}
}

@book{KleinbergTardos,
  author    = {Jon Kleinberg and {\'E}va Tardos},
  title     = {Algorithm Design},
  publisher = {Pearson/Addison--Wesley},
  year      = {2006},
  address   = {Boston},
  isbn      = {978-0-321-29535-4}
}

@article{DelPiaKhajavirad2021,
  author  = {Del Pia, Alberto and Khajavirad, Aida},
  title   = {The Running Intersection Relaxation of the Multilinear Polytope},
  journal = {Mathematics of Operations Research},
  year    = {2021},
  volume  = {46},
  number  = {3},
  pages   = {1008--1037},
  doi     = {10.1287/moor.2021.1121}
}

@book{ConfortiCornuejolsZambelli2014,
  author    = {Conforti, Michele and Cornu{\'e}jols, G{\'e}rard and Zambelli, Giacomo},
  title     = {Integer Programming},
  series     = {Graduate Texts in Mathematics},
  volume     = {271},
  publisher  = {Springer},
  year       = {2014},
}

@article{BorosHammer2002,
  author  = {Boros, Endre and Hammer, Peter L.},
  title   = {Pseudo-Boolean Optimization},
  journal = {Discrete Applied Mathematics},
  volume  = {123},
  pages   = {155--225},
  year    = {2002},
  doi     = {10.1016/S0166-218X(01)00341-9}
}

@article{DelPiaKhajavirad2018,
  author  = {Del Pia, Alberto and Khajavirad, Aida},
  title   = {The Multilinear Polytope for Acyclic Hypergraphs},
  journal = {SIAM Journal on Optimization},
  volume  = {28},
  number  = {2},
  pages   = {1049--1076},
  year    = {2018},
  doi     = {10.1137/16M1095998}
}

@article{DelPiaDiGregorio2023,
    author  = {Del Pia, Alberto and Di Gregorio, Silvia},
    title   = {On the complexity of binary polynomial optimization over acyclic hypergraphs},
    journal = {Algorithmica},
    volume  = {85},
    pages   = {2189--2213},
    year    = {2023},
    doi     = {10.1007/s00453-022-01086-9}
}

@article{CapelliDelPiaDiGregorio2026,
    author  = {Capelli, Florent and Del Pia, Alberto and Di Gregorio, Silvia},
    title   = {A Knowledge Compilation Take on Binary Polynomial Optimization},
    journal = {Mathematical Programming},
    year    = {2026},
    doi     = {10.1007/s10107-026-02375-9},
    note    = {In press}
}

@techreport{WainwrightJordan2004,
    author      = {M. J. Wainwright and M. I. Jordan},
    title       = {Treewidth-based conditions for exactness of the {S}herali-{A}dams and {L}asserre relaxations},
    institution = {University of California},
    number      = {671},
    year        = {2004}
}

@incollection{Laurent2009,
    author    = {M. Laurent},
    title     = {Sums of squares, moment matrices and optimization over polynomials},
    booktitle = {Emerging Applications of Algebraic Geometry},
    series    = {The IMA Volumes in Mathematics and its Applications},
    volume    = {149},
    pages     = {157--270},
    publisher = {Springer},
    year      = {2009},
    doi       = {10.1007/978-0-387-09686-5_7}
}

@article{BienstockMunoz2018,
    author  = {Daniel Bienstock and Gonzalo Mu{\~n}oz},
    title   = {{LP} formulations for polynomial optimization problems},
    journal = {SIAM Journal on Optimization},
    volume  = {28},
    number  = {2},
    pages   = {1121--1150},
    year    = {2018},
    doi     = {10.1137/15M1054079}
}

@article{DelPiaKhajavirad2023,
    author  = {Del Pia, Alberto and Khajavirad, Aida},
    title   = {A polynomial-size extended formulation for the multilinear polytope of $\beta$-acyclic hypergraphs},
    journal = {Mathematical Programming},
    volume  = {207},
    number  = {1--2},
    pages   = {269--301},
    year    = {2024},
    doi     = {10.1007/s10107-023-02009-4}
}

@article{DelPiaKhajaviradSahinidis2020,
  author  = {Del Pia, Alberto and Khajavirad, Aida and Sahinidis, Nikolaos V.},
  title   = {On the Impact of Running Intersection Inequalities for Globally Solving Polynomial Optimization Problems},
  journal = {Mathematical Programming Computation},
  volume  = {12},
  number  = {2},
  pages   = {165--191},
  year    = {2020},
  doi     = {10.1007/s12532-019-00169-z}
}

@article{CramaRodriguezHeck2017,
  author  = {Crama, Yves and Rodr{\'\i}guez-Heck, Elisabeth},
  title   = {A Class of Valid Inequalities for Multilinear 0--1 Optimization Problems},
  journal = {Discrete Optimization},
  volume  = {25},
  pages   = {28--47},
  year    = {2017},
  doi     = {10.1016/j.disopt.2017.02.001}
}

@article{Bernasconi1987,
  author  = {Bernasconi, J.},
  title   = {Low Autocorrelation Binary Sequences: Statistical Mechanics and Configuration Space Analysis},
  journal = {Journal de Physique},
  volume  = {48},
  pages   = {559--567},
  year    = {1987},
  doi     = {10.1051/jphys:01987004804055900}
}

@misc{POLIP,
  author       = {{POLIP}},
  title        = {{POLIP}: Library for Polynomially Constrained Mixed-Integer Programming},
  howpublished = {\url{http://polip.zib.de}},
  year         = {2014},
  note         = {Accessed October 13, 2026}
}

@misc{MINLPLib,
  author       = {{MINLPLib}},
  title        = {{MINLPLib}: A Library of Mixed-Integer and Continuous Nonlinear Programming Instances},
  howpublished = {\url{https://www.minlplib.org}},
  year = {2026},
  note         = {Accessed October 2026}
}

@misc{Gurobi,
  author       = {{Gurobi Optimization, LLC}},
  title        = {Gurobi Optimizer Reference Manual, Version 13.0},
  howpublished = {\url{https://www.gurobi.com}},
  year         = {2025}
}

@article{FischettiLodi2007,
  author  = {Matteo Fischetti and Andrea Lodi},
  title   = {Optimizing over the First {C}hv{\'a}tal Closure},
  journal = {Mathematical Programming},
  volume  = {110},
  pages   = {3--20},
  year    = {2007},
  doi     = {10.1007/s10107-006-0054-8}
}

@article{DelPiaKhajavirad2016,
  author  = {Del Pia, Alberto and Khajavirad, Aida},
  title   = {A Polyhedral Study of Binary Polynomial Programs},
  journal = {Mathematics of Operations Research},
  volume  = {42},
  number  = {2},
  pages   = {389--410},
  year    = {2017},
  doi     = {10.1287/moor.2016.0804}
}

@article{LiersMarinariPagaczEtal2010,
  author  = {Liers, Frauke and Marinari, Enzo and Pagacz, Ulrike and
             Ricci-Tersenghi, Federico and Schmitz, Vera},
  title   = {A non-disordered glassy model with a tunable interaction range},
  journal = {Journal of Statistical Mechanics: Theory and Experiment},
  volume  = {2010},
  number  = {5},
  pages   = {L05003},
  year    = {2010},
  doi     = {10.1088/1742-5468/2010/05/L05003}
}

@article{DelPiaWalter2024,
  author  = {Del Pia, Alberto and Walter, Matthias},
  title   = {Simple odd {$\beta$}-cycle inequalities for binary polynomial optimization},
  journal = {Mathematical Programming},
  volume  = {206},
  number  = {1--2},
  pages   = {203--238},
  year    = {2024},
  doi     = {10.1007/s10107-023-01992-y}
}

@article{BuchheimCramaRodriguezHeck2019,
  author  = {Christoph Buchheim and Yves Crama and Elisabeth Rodr{\'i}guez-Heck},
  title   = {Berge-acyclic multilinear 0--1 optimization problems},
  journal = {European Journal of Operational Research},
  volume  = {273},
  number  = {1},
  pages   = {102--107},
  year    = {2019},
  doi     = {10.1016/j.ejor.2018.07.045}
}

@article{DelPiaKhajavirad2026,
  author  = {Del Pia, Alberto and Khajavirad, Aida},
  title   = {The complete edge relaxation for binary polynomial optimization},
  journal = {Mathematical Programming},
  year    = {2026},
  doi     = {10.1007/s10107-026-02390-w},
  note    = {In press}
}

@misc{PORTA,
  author = {Christof, Thomas and L{\"o}bel, Andreas},
  title  = {{PORTA}: {POlyhedron} {Representation} {Transformation} {Algorithm}},
  year = {1997},
  howpublished = {\url{https://porta.zib.de}}
}

\end{document}